\documentclass[11pt,reqno]{amsart}

\usepackage[a4paper,textwidth=6.5in,top=25mm,bottom=25mm,headheight=12pt,headsep=12pt]{geometry}
\usepackage[utf8]{inputenc}
\usepackage{amsmath,amssymb,amsfonts,mathrsfs,mathtools}
\usepackage{enumitem}
\usepackage{array}
\usepackage{microtype}
\usepackage{xcolor}
\usepackage{tikz}
\usetikzlibrary{arrows.meta,calc}
\usepackage[section]{placeins}
\definecolor{navyink}{HTML}{183548}
\definecolor{seagreen}{HTML}{006F71}
\definecolor{oxide}{HTML}{A34C21}
\definecolor{glow}{HTML}{EFF5F6}

\usepackage{cite}
\makeatletter
\def\hyper@nopatch@thm{}
\makeatother
\usepackage[colorlinks=true,citecolor=blue,linkcolor=blue,urlcolor=blue]{hyperref}

\allowdisplaybreaks[2]
\setlist{topsep=4pt plus 1pt minus 1pt,itemsep=2pt,parsep=0pt}
\numberwithin{equation}{section}

\newtheorem{theorem}{Theorem}[section]
\newtheorem{proposition}[theorem]{Proposition}
\newtheorem{lemma}[theorem]{Lemma}
\theoremstyle{definition}
\newtheorem{condition}[theorem]{Condition}
\theoremstyle{remark}
\newtheorem{remark}[theorem]{Remark}

\title[Sharp nonuniqueness for Calder\'on's problem]
{Sharp nonuniqueness for Calder\'on's problem\\below $W^{1,2}$}

\author{Lu Chen}
\address[Lu Chen]{Key Laboratory of Algebraic Lie Theory and Analysis, Ministry of Education, School of Mathematics and Statistics, Beijing Institute of Technology, Beijing 100081, PR China}
\email{chenlu5818804@163.com}

\author{Yan Jiang}
\address[Yan Jiang]{Department of Mathematics, City University of Hong Kong, Hong Kong SAR, China}
\email{yjian24@cityu.edu.hk}

\author{Hongyu Liu}
\address[Hongyu Liu]{Department of Mathematics, City University of Hong Kong, Hong Kong SAR, China}
\email{hongyu.liuip@gmail.com, hongyliu@cityu.edu.hk}

\author{Longyue Tao}
\address[Longyue Tao]{Department of Mathematics, City University of Hong Kong, Hong Kong SAR, China}
\email{sdyctly@163.com, longyue.tao@my.cityu.edu.hk}

\date{}
\hypersetup{
  hypertexnames=false,
  pdfauthor={Lu Chen, Yan Jiang, Hongyu Liu, and Longyue Tao},
  pdftitle={Sharp nonuniqueness for Calder\'on's problem below W(1,2)}
}
\begin{document}
\raggedbottom
\setlength{\abovedisplayskip}{7pt plus 2pt minus 2pt}
\setlength{\belowdisplayskip}{7pt plus 2pt minus 2pt}
\setlength{\abovedisplayshortskip}{0pt plus 2pt}
\setlength{\belowdisplayshortskip}{4pt plus 2pt minus 2pt}

\begin{abstract}
For every $n\geq3$, $1\leq p<2$ and bounded Lipschitz domain $\Omega\subset\mathbb{R}^n$, we construct two distinct real, uniformly elliptic scalar conductivities in $W^{1,p}(\Omega)\setminus W^{1,2}(\Omega)$ with identical full Dirichlet-to-Neumann maps.
Both equal one outside a prescribed ball $B\Subset\Omega$.
Together with the $W^{1,2}$ uniqueness theorem in our companion work~\cite[Theorem~1.2]{chen2026determining}, this proves that $p=2$ is the sharp exponent for uniqueness in the first-order Sobolev scale.
\end{abstract}

\maketitle

\section{Introduction}\label{sec:introduction}
\subsection{Motivation and main result}\label{sec:problem}
Let $\Omega\subset\mathbb{R}^n$, $n\geq3$, be a bounded Lipschitz domain, and let $\gamma$ be a real-valued scalar conductivity on $\Omega$.
For $\varphi\in H^{1/2}(\partial\Omega)$, let $u\in H^1(\Omega)$ be the unique weak solution of
\begin{equation}\label{eq:conductivity}
 \operatorname{div}(\gamma\nabla u)=0\quad\text{in }\Omega,\qquad
 u=\varphi\quad\text{on }\partial\Omega,
\end{equation}
where $\gamma$ satisfies the uniform ellipticity condition
\begin{equation}\label{eq:ellipticity}
 0<\gamma_{\min}\leq\gamma(x)\leq\gamma_{\max}<\infty
 \quad\text{for almost every }x\in\Omega.
\end{equation}
The Dirichlet-to-Neumann map $\Lambda_{\gamma,\Omega}:H^{1/2}(\partial\Omega)\to H^{-1/2}(\partial\Omega)$ assigns to each boundary voltage the resulting normal current flux.
For $\psi\in H^{1/2}(\partial\Omega)$ and any $v\in H^1(\Omega)$ with trace $\psi$, it is defined weakly by
\begin{equation}\label{eq:dn-intro}
 \langle\Lambda_{\gamma,\Omega}\varphi,\psi\rangle
 =\int_\Omega\gamma\nabla u\cdot\nabla v\,\mathrm{d}x.
\end{equation}
The weak equation for $u$ makes this pairing independent of the extension $v$.

The isotropic Calder\'on problem~\cite{calderon2006inverse} asks whether the full Dirichlet-to-Neumann map uniquely determines $\gamma$.
We seek the smallest $p\in[1,\infty]$ for which
\begin{equation}\label{eq:inverse-problem}
 \Lambda_{\gamma_1,\Omega}=\Lambda_{\gamma_2,\Omega}
 \quad\Longrightarrow\quad
 \gamma_1=\gamma_2\quad\text{a.e. in }\Omega
\end{equation}
holds for all $\gamma_1,\gamma_2\in W^{1,p}(\Omega)$ satisfying~\eqref{eq:ellipticity}.

The optimal regularity for uniqueness in Calder\'on's problem has long been open~\cite{brown2003uniqueness,brown2022inverse}.
Our companion work~\cite[Theorem~1.2]{chen2026determining} proves uniqueness at $p=2$ and hence for all $p\geq2$.
The following counterexamples settle the remaining range $1\leq p<2$.

\begin{theorem}\label{thm:below}
Let $\Omega$ be as above.
For every $1\leq p<2$ and every open ball $B_*\Subset\Omega$, there exist two real-valued scalar conductivities $\gamma_1,\gamma_2\in W^{1,p}(\Omega)\setminus W^{1,2}(\Omega)$ satisfying~\eqref{eq:ellipticity} with common bounds such that
\[
 \gamma_1=\gamma_2=1\quad\text{in }\Omega\setminus B_*,
 \qquad
 \Lambda_{\gamma_1,\Omega}=\Lambda_{\gamma_2,\Omega},
\]
while $\gamma_1\neq\gamma_2$ on a set of positive measure in $B_*$.
The pair may depend on $p$.
\end{theorem}

\begin{remark}\label{rem:sharpness}
Uniqueness in~\cite[Theorem~1.2]{chen2026determining} rules out simultaneous membership in $W^{1,2}(\Omega)$.
Section~\ref{sec:global} proves directly that neither conductivity belongs to $W^{1,2}(\Omega)$.
The construction is independent of the uniqueness proof.
\end{remark}

\begin{remark}\label{rem:fractional}\label{rem:counterexamples}
We treat $s=1$ in the Sobolev scale $W^{s,p}(\Omega)$.
For $0<s<1$, see our companion work~\cite[Theorems~1.2 and~1.3]{chen2026revisiting}.
\end{remark}

\begin{remark}\label{rem:ellipticity}
The sharp threshold $p=2$ depends on the uniform ellipticity condition~\eqref{eq:ellipticity}.
Without a uniform positive lower bound, even two distinct smooth conductivities that are positive almost everywhere can yield the same variational boundary energy for every prescribed boundary voltage~\cite[v3, Theorem~1.1(ii)]{chen2026revisiting}.
\end{remark}

\subsection{Historical development}\label{sec:history}
For $n\geq3$, Brown and Uhlmann conjectured uniqueness for uniformly elliptic conductivities in $W^{1,p}(\Omega)$ with $p>n$ (see Brown and Torres~\cite{brown2003uniqueness}).
Haberman and Tataru~\cite{haberman2013uniqueness} proved uniqueness for $C^1(\overline{\Omega})$ conductivities and for Lipschitz conductivities with sufficiently small $\|\nabla\log\gamma\|_{L^\infty(\Omega)}$.
Caro and Rogers~\cite{caro2016global} removed the smallness assumption for Lipschitz conductivities.
For conductivities with unbounded gradients, Haberman~\cite{haberman2015uniqueness} reached the scale-critical exponent $p=n$ in dimensions $n=3,4$.
In our companion work~\cite[Theorems~1.1 and~1.2]{chen2026determining}, we settle the remaining cases $n\geq5$ at $p=n$ and lower the integrability exponent to $p=2$ in every dimension $n\geq3$.

For anisotropic conductivities, the Dirichlet-to-Neumann map is invariant under diffeomorphisms that fix the boundary pointwise~\cite{uhlmann2009electrical}.
Using a singular change of variables, Greenleaf, Lassas and Uhlmann~\cite{greenleaf2003anisotropic,greenleaf2003nonuniqueness} constructed anisotropic conductivities in dimensions $n\geq3$ that conceal an entire subdomain from boundary measurements.
Kohn, Shen, Vogelius and Weinstein~\cite{kohn2008cloaking} extended this construction to dimension two.
In the plane, Astala, Lassas and P\"aiv\"arinta~\cite{astala2016borderlines} also constructed a degenerate anisotropic conductivity that gives the same variational boundary energy as a homogeneous conductor containing a perfectly insulating disk.
For scalar conductivities in dimensions $n\geq3$, uniqueness from variational boundary energies can fail if either ellipticity bound is dropped~\cite[v3, Theorem~1.1(ii)--(iii)]{chen2026revisiting}.

In dimension two, Astala and P\"aiv\"arinta~\cite{astala2006calderon} proved uniqueness for scalar conductivities under uniform ellipticity alone.
On a ball in dimension three, however, OpenAI~\cite{openai2026nonuniqueness} constructed two distinct uniformly elliptic scalar conductivities in $L^\infty$ with identical full Dirichlet-to-Neumann maps.
In every dimension $n\geq3$, we constructed a single pair of such conductivities belonging to $W^{s,p}$ for all $0<s<1$ and $1\leq p<\infty$ with $sp<1$~\cite[v3, Theorem~1.2]{chen2026revisiting}.

The latter construction allows jumps across smooth interfaces.
A nonzero jump contributes a surface measure to the distributional gradient and precludes even $W^{1,1}$ regularity.
In the same work~\cite[v3, Remark~1.4 and Appendix~B.2]{chen2026revisiting}, we outlined a possible construction of $W^{1,p}$ counterexamples in dimension three for $1\leq p<2$.
The difficulty is to match the traces of the conductivity across the interfaces and control its gradient over infinitely many generations while preserving the boundary current for every prescribed voltage.

\subsection{The sharp exponent}\label{sec:counterexamples}
We change the conductivity without affecting boundary measurements by means of an auxiliary potential $w$ of finite Dirichlet energy.
The branching scales that keep this energy finite force the conductivity gradient out of $L^2(\Omega)$ while keeping it in $L^p(\Omega)$ for the prescribed $p<2$.

\subsection{Organization of the paper}\label{sec:organization}
Section~\ref{sec:global} reduces the problem to prescribing boundary currents on a binary tree of domains.
Section~\ref{sec:core} constructs two potentials for a common matrix conductivity at each split.
Section~\ref{sec:scalar} replaces the matrix by a scalar conductivity while preserving both currents.
In Section~\ref{sec:assembly} we join the potentials along the tree to prove Theorem~\ref{thm:below}.
Appendix~\ref{app:packets} proves Proposition~\ref{prop:collar}.

\section{Reduction and geometric construction}\label{sec:global}
Fix $n,\Omega,B_*$ as in Theorem~\ref{thm:below} and $1<p<2$.
The case $p=1$ follows by inclusion.
By linearity it suffices to consider real data.
Implicit constants may depend on the construction.

\subsection{Prescribed boundary currents}\label{sec:current-problem}
Let $D\subset\mathbb{R}^n$ be a smooth bounded domain with connected boundary.
For an integer $B\geq2$, let $S_i x=rOx+t_i$, $1\leq i\leq B$, where $0<r<1$ and $O$ is orthogonal.
Assume that the $S_i\overline D$ lie in $D$, are pairwise disjoint and have connected complement there.
Set
\[
 M=D\setminus\bigcup_{i=1}^B S_i\overline D,\qquad
 \Gamma_0=\partial D,\qquad \Gamma_i=S_i\Gamma_0\quad(1\leq i\leq B).
\]
Let $\mu_0$ be a probability measure with smooth positive density on $\Gamma_0$ and put $\mu_i=(S_i)_*\mu_0$ for $i\geq1$.
For $z\in H^1(M)$ write $m_i z=\int_{\Gamma_i}\operatorname{tr}z\,\mathrm{d}\mu_i$ ($0\leq i\leq B$).

\begin{condition}\label{cond:local}
There exist a uniformly elliptic scalar conductivity $b\in W^{1,p}(M)$ with smooth positive trace on $\Gamma_0$ and potentials $V_1,\ldots,V_B\in H^1(M)$, each constant on every boundary component of $M$, such that
\begin{align}
 (\operatorname{tr}_{\Gamma_i}b)\circ S_i&=\operatorname{tr}_{\Gamma_0}b
 &&(1\leq i\leq B),\label{eq:trace-local}\\
 \int_M b\nabla V_i\cdot\nabla z\,\mathrm{d}x&=m_0z-m_i z
 &&(z\in H^1(M)).\label{eq:flux-local}
\end{align}
\end{condition}

One conductivity $b$ must realize all $B$ currents $\mu_0-\mu_i$.

\begin{proposition}\label{prop:transfer}
Suppose that Condition~\ref{cond:local} holds and that $B,r$ satisfy
\begin{equation}\label{eq:ratios}
 Br^{n-p}<1<Br^{n-2}.
\end{equation}
Then the conclusion of Theorem~\ref{thm:below} holds for this $p$.
Extending each $\gamma_j$ by one outside $\Omega$ gives $\gamma_j-1\in W^{1,p}(\mathbb{R}^n)$.
\end{proposition}

\subsection{Iteration and nonuniqueness}\label{sec:iteration}
\begin{proof}[Proof of Proposition~\ref{prop:transfer}]
\textit{Step 1. The first conductivity.}
Choose a similarity $T_\varnothing$ of ratio $R_0$ with $T_\varnothing\overline D\subset B_*$.
Index the copies of $D$ by finite words over $\{1,\ldots,B\}$, starting with the empty word $\varnothing$.
For $|\nu|=l$ set
\[
 T_{\nu i}=T_\nu S_i,\quad R_l=R_0r^l,\quad D_\nu=T_\nu D,\quad
 M_\nu=T_\nu M,\quad \gamma_1|_{M_\nu}=b\circ T_\nu^{-1}.
\]
Extend the logarithm of the trace on $\partial D_\varnothing$ to a function $g\in C_c^\infty(B_*)$ and put $\gamma_1=\mathrm{e}^g$ outside $D_\varnothing$.
Set $\gamma_1=1$ on the residual set $\bigcap_N\bigcup_{|\nu|=N}\overline D_\nu$, which is null since $Br^n<1$.
Then $\gamma_1$ is uniformly elliptic and equals one off $B_*$.

Scaling on the $B^l$ copies gives
\begin{equation}\label{eq:gradcost}
 \sum_{|\nu|=l}\int_{M_\nu}|\nabla\gamma_1|^p\,\mathrm{d}x
 =R_0^{n-p}(Br^{n-p})^l\|\nabla b\|_{L^p(M)}^p .
\end{equation}
The series converges by~\eqref{eq:ratios}.
Integration by parts outside $D_\varnothing$ and on the $M_\nu$ with $|\nu|<N$ produces intermediate boundary terms that cancel by~\eqref{eq:trace-local}.
The omitted volume and remaining interface area are $O((Br^n)^N)$ and $O((Br^{n-1})^N)$, respectively.
Both tend to zero, so the piecewise gradient is the weak gradient and $\gamma_1-1\in W^{1,p}(\mathbb{R}^n)$.

\medskip
\noindent\textit{Step 2. The auxiliary potential.}
Normalize each $V_i$ to have zero outer trace and extend it by its constant traces into the holes and by zero outside $D$.
By the trace theorem and the weak maximum principle~\cite[Theorem~8.1]{gilbarg2001elliptic}, the extension belongs to $H^1(\mathbb{R}^n)\cap L^\infty(\mathbb{R}^n)$ and its gradient vanishes off $\overline M$.

Following~\cite[Section~5]{openai2026nonuniqueness} and~\cite[v3, Section~5.3]{chen2026revisiting}, choose signed currents satisfying
\[
 Q_\varnothing=\sum_i Q_i=0,\qquad \sum_i|Q_i|=1,\qquad
 Q_{\nu i}=Q_\nu/B\quad(|\nu|\geq1).
\]
Thus $\sum_iQ_{\nu i}=Q_\nu$, $\sum_i|Q_{\nu i}|\lesssim B^{-|\nu|}$ and $\sum_{|\nu|=l}|Q_\nu|=1$ for $l\geq1$.
See Figures~\ref{fig:cell} and~\ref{fig:flow} for a binary split and the case $B=3$.

\begin{figure}[htbp]
\begin{minipage}[t]{.49\linewidth}\centering
\begin{tikzpicture}[font=\small,>=Stealth,baseline=-1.16cm]
\draw[navyink,fill=glow,thick] (0,0) ellipse (3.45 and 1.1);
\foreach \i/\col in {-1/seagreen,1/oxide}{
 \draw[\col,fill=white,thick] (1.53*\i,0) ellipse (1.04 and .53);
 \draw[\col,thick,->] (2.31*\i,.16)--(2.96*\i,.37);
}
\node[seagreen] at (-1.53,0) {$(-\mu_-,0)$};
\node[oxide] at (1.53,0) {$(0,-\mu_+)$};
\draw[navyink,thick,->] (0,.62)--(0,1.45);
\node[navyink,right] at (.03,1.31) {$(\mu_0,\mu_0)$};
\end{tikzpicture}
\caption{Currents at one binary split.}\label{fig:cell}
\end{minipage}\hfill
\begin{minipage}[t]{.49\linewidth}\centering
\begin{tikzpicture}[font=\small,baseline=-1.16cm]
\foreach \i/\col/\val/\leftval in {-1/seagreen/{+1/2}/{+1/6},0/oxide/{-1/4}/{-1/12},1/oxide/{-1/4}/{-1/12}}{
 \draw[\col,thick] (0,1.17)--(2.47*\i,.17);
 \foreach \j in {-1,0,1}{
  \draw[\col,thick] (2.47*\i,.17)--(2.47*\i+.72*\j,-.66);
 }
 \node[\col,inner sep=1pt] at (2.47*\i,-.94) {$3\times(\leftval)$};
 \node[\col,fill=white,inner sep=2pt] at (2.47*\i,.17) {$\val$};
}
\node[navyink,fill=white,inner sep=2.5pt] at (0,1.17) {$Q_\varnothing=0$};
\end{tikzpicture}
\caption{Conservation for $B=3$.}\label{fig:flow}
\end{minipage}
\end{figure}

The factor $R_l^{2-n}$ compensates for the current scaling in~\eqref{eq:flux-local}.
\begin{equation}\label{eq:potentialcost}
 \begin{aligned}
 Z_l&=-R_l^{2-n}\sum_{|\nu|=l}\sum_i Q_{\nu i} V_i\circ T_\nu^{-1},\\
 \|Z_l\|_\infty+\|\nabla Z_l\|_2^2&\lesssim B^{-l}R_l^{2-n}.
 \end{aligned}
\end{equation}
The bound follows by scaling and disjointness.
Since $B^{-l}R_l^{2-n}=R_0^{2-n}(Br^{n-2})^{-l}$, the sums $w_N=\sum_{l<N}Z_l$ converge in $H^1_0(B_*)\cap L^\infty(B_*)$ to some $w$ supported in $\overline D_\varnothing$.

For $z\in H^1(B_*)$ write $\langle z\rangle_\nu=m_0(z\circ T_\nu)$.
By current conservation and $Q_\varnothing=0$, summing~\eqref{eq:flux-local} gives
\begin{equation}\label{eq:terminal}
 \begin{aligned}
 \int_{B_*}\gamma_1\nabla w_N\cdot\nabla z\,\mathrm{d}x
 &=\sum_{|\nu|<N}\sum_i Q_{\nu i}(\langle z\rangle_{\nu i}-\langle z\rangle_\nu)\\
 &=\sum_{|\nu|=N}Q_\nu\langle z\rangle_\nu .
 \end{aligned}
\end{equation}
Choose $z$ smooth with $z|_{\overline D_i}=\mathbf1_{\{Q_i>0\}}$.
The last sum equals $\sum_{Q_i>0}Q_i=1/2$ for every $N\geq1$, so $w\neq0$.

\medskip
\noindent\textit{Step 3. Equality of the Dirichlet-to-Neumann maps.}
Let $u\in H^1(\Omega)$ be $\gamma_1$-harmonic.
Testing with $V_i\circ T_\nu^{-1}\in H^1_0(\Omega)$ gives $\langle u\rangle_{\nu i}=\langle u\rangle_\nu$ by~\eqref{eq:flux-local}.
All interface averages equal $c:=\langle u\rangle_\varnothing$.
For $|\nu|=N$, interior H\"older regularity~\cite[Theorem~8.22]{gilbarg2001elliptic} gives $\sup_{\partial D_\nu}|u-c|\leq\operatorname{osc}_{\partial D_\nu}u\lesssim_u R_N^\alpha$ for some $\alpha>0$.
Since $\sum_{|\nu|=N}|Q_\nu|=1$, taking $z=(u-c)\phi$ in~\eqref{eq:terminal} and passing to the limit yields
\begin{equation}\label{eq:target}
 \int_{B_*}\gamma_1\nabla w\cdot\nabla\big((u-c)\phi\big)\,\mathrm{d}x=0
 \qquad(\phi\in C^\infty(\overline{B_*})).
\end{equation}

Extend $w$ by zero and choose $\delta\in\mathbb{R}$ independently of $u$ with $0<|\delta|\|w\|_\infty<1$.
Set
\[
 \rho=1+\delta w,\qquad \gamma_2=\rho^2\gamma_1,\qquad v=c+(u-c)/\rho .
\]
Since $u$ is bounded on $B_*$, $\rho$ is bounded away from zero and $p<2$, the Sobolev chain and product rules~\cite[Chapter~7]{gilbarg2001elliptic} give $v\in H^1(\Omega)$ and $\gamma_2-1\in W^{1,p}(\mathbb{R}^n)$.
Then $\gamma_2$ is uniformly elliptic, $\gamma_2\neq\gamma_1$ on the set $\{w\neq0\}$ of positive measure, and $v=u$ outside $B_*$.
For $\phi\in C^\infty(\overline\Omega)$, testing the equation for $u$ with $(\rho-1)\phi$ and using~\eqref{eq:target} yields the multiplier identity~\cite[v3, Proposition~5.1]{chen2026revisiting}
\[
 \begin{aligned}
 \int_\Omega\gamma_2\nabla v\cdot\nabla\phi\,\mathrm{d}x
 &=\int_\Omega\gamma_1\nabla u\cdot\nabla(\rho\phi)\,\mathrm{d}x\\
 &\quad-\delta\int_{B_*}\gamma_1\nabla w\cdot\nabla((u-c)\phi)\,\mathrm{d}x\\
 &=\int_\Omega\gamma_1\nabla u\cdot\nabla\phi\,\mathrm{d}x.
 \end{aligned}
\]
By density the identity holds for all $\phi\in H^1(\Omega)$, so $v$ is $\gamma_2$-harmonic and~\eqref{eq:dn-intro} gives $\Lambda_{\gamma_1,\Omega}=\Lambda_{\gamma_2,\Omega}$.

\medskip
\noindent\textit{Step 4. Failure of $W^{1,2}$ regularity.}
Since $V_i$ is constant on each boundary component, we have $\int_M\nabla V_i\,\mathrm{d}x=0$ by the divergence theorem.
If $b$ were constant, testing~\eqref{eq:flux-local} with the coordinate functions would give $m_0x=m_ix$ for all $i$, whereas the barycenters $m_ix=rO m_0x+t_i$ are distinct.

If $\gamma_1\in W^{1,2}(\Omega)$, then $b\in W^{1,2}(M)$ with $\|\nabla b\|_2>0$ by connectedness.
But~\eqref{eq:gradcost} at exponent two gives a divergent series since $Br^{n-2}>1$.
Finally, $\rho^{-2}\in H^1(\Omega)\cap L^\infty(\Omega)$, so $\gamma_2\in W^{1,2}(\Omega)$ would imply $\gamma_1=\rho^{-2}\gamma_2\in W^{1,2}(\Omega)$.
\end{proof}

\subsection{Construction of the branching domains}\label{sec:geometry}
Arranging the $B$ holes in Condition~\ref{cond:local} as leaves of a finite binary tree reduces each split to two prescribed currents.

Set $d=n-2$ and write $(u_1,\ldots,u_d,x,v)=(z,\widehat u,x,v)$.
For $d\geq2$ let $Y$ be a smooth closed hypersurface in $(\widehat u,v)$-space diffeomorphic to $\mathbb{S}^{d-1}$.
Use normal coordinates $(\widehat u,v)=y+w\nu_y$, where $\nu_y$ is the outer unit normal to $Y$.
For $d=1$ take $Y$ to be a point, set $w=v$, $|Y|=J=1$ and omit the fiber variables.

In $(x,w,z)$ rotate a smooth simple closed curve $\Gamma\subset\{(R,z):R>0\}$ about the $z$-axis.
Taking the product with $Y$ gives an interface with coordinates $(\theta,\alpha,y)$.
Choose $\Gamma$ so that $\alpha$ has period $2\pi$.
With $\sigma$ denoting arc length, require
\begin{equation}\label{eq:winding}
 x+\mathrm{i} w=R\mathrm{e}^{\mathrm{i}\theta},\qquad
 \mathrm{d}\alpha=\frac{\mathrm{d}\sigma}{mR},\qquad
 \oint_\Gamma\frac{\mathrm{d}\sigma}{R}=2\pi m,\quad m=m_\Gamma\in\mathbb{N}_{>0}.
\end{equation}

\begin{proposition}\label{prop:packing}
Let $1<p<2$ and
\begin{equation}\label{eq:fit}
 C_d=\begin{cases}2,&d=1,\\1+\sqrt2,&d\geq2,\end{cases}
 \qquad B=\lfloor C_d^d\rfloor+1,\qquad P=\lceil B/2\rceil .
\end{equation}
For every contraction ratio
\begin{equation}\label{eq:packing-rates}
 B^{-1/d}<r<\min\{B^{-1/(n-p)},C_d^{-1}\}
\end{equation}
there is a finite binary tree of smooth domains with root $D$ and leaves $rOD+t_i$, $1\leq i\leq B$, for a single orthogonal transformation $O$.
Each parent contains the disjoint closures of its two children and remains connected after their removal.
The data in~\eqref{eq:face-data} agree across each interface and are preserved by the similarities from the root to the leaves.
Moreover, $B,r$ satisfy~\eqref{eq:ratios}.
\end{proposition}

\begin{proof}
Since $P\leq B-1\leq C_d^d<B$ and $d<n-p$, the interval in~\eqref{eq:packing-rates} is nonempty.
Every such $r$ satisfies~\eqref{eq:ratios} and $Pr^d<1<Br^d$.
We cyclically permute the long axes to fit $P$ pairs of copies and separate each pair in the transverse plane (Figure~\ref{fig:splits}).

\medskip
\noindent\textit{Step 1. Subdivision along the first axis.}
Let $O$ cyclically permute the long axes $e_i\mapsto e_{i+1}$ modulo $d$ and fix $x,v$.
Choose the half-lengths $L_i$ and maximal depth $J_*$ by setting
\[
 L_i=P^{-(i-1)/d},\quad J_*=\lceil\log_2P\rceil,\quad
 \beta^{J_*+1}=(1+rP^{1/d})/2,\quad \beta'=(1+\beta)/2.
\]
Then $PrL_d=rP^{1/d}<\beta^{J_*+1}<1$ and $rL_i/L_{i+1}=PrL_d$ for $i<d$.

At depth $j$ a node with $h$ positions has axial half-length $\ell=\beta^jh/P$, starting with $h=P$ at the root.
For $h>1$ allocate $\lfloor h/2\rfloor$ and $\lceil h/2\rceil$ positions to the two children and divide $[-\beta'\ell,\beta'\ell]$ in the same proportions.
Center each child with $h'$ positions in its subinterval and give it half-length $\beta\ell h'/h$.
Since $\beta<\beta'$, the intervals are strictly separated.
The other axes remain fixed.
When $h=1$, we have $j\leq J_*$ and $\beta\ell\geq\beta^{J_*+1}/P>rL_d$, leaving room for the rotated copy.

\medskip
\noindent\textit{Step 2. Separation in the transverse plane.}
Since $r<C_d^{-1}$, we can choose $\Delta>0$ so small that $2\Delta+A^2r^2+2r<1$, where $A=0$ for $d=1$ and $A=1+2\Delta$ otherwise.
For $s>0$ put $\mathcal{K}_s=(\{0\}\times[-As,As])+\overline B_s^2$.
The two translates below lie on opposite sides of the axis with $|x|\geq\Delta s$.
Since $|(x,v)|/s\leq\sqrt{(r+\Delta)^2+A^2r^2}+r<1-\Delta$, we have
\begin{equation}\label{eq:interior}
 (\pm(r+\Delta)s,0)+r\mathcal{K}_s\ \subset\
 \{\Delta s\leq |(x,v)|\leq (1-\Delta)s\}.
\end{equation}

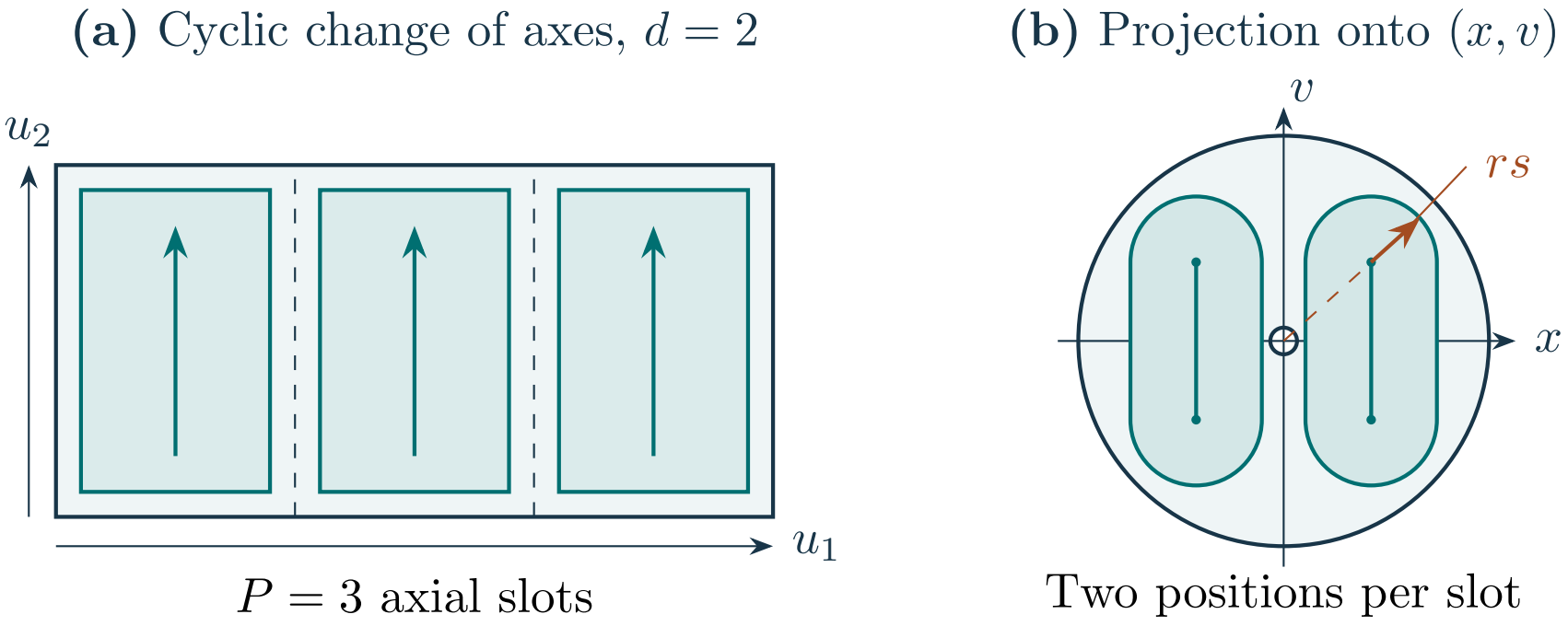
\begin{figure}[tbp]
\centering
\begin{tikzpicture}[font=\small,>=Stealth,scale=.78]
\begin{scope}[shift={(-4,0)}]
\node[navyink] at (0,2.835) {\textbf{(a)} Cyclic change of axes, $d=2$};
\draw[navyink,thick,fill=glow] (-3.3,-1.62) rectangle (3.3,1.62);
\foreach \x in {-2.2,0,2.2}{
 \draw[seagreen,thick,fill=seagreen!14] (\x-.87,-1.39) rectangle (\x+.87,1.39);
 \draw[seagreen,->,thick] (\x,-1.06)--(\x,1.06);
}
\foreach \x in {-1.1,1.1}{\draw[navyink,dashed] (\x,-1.62)--(\x,1.62);}
\draw[->,navyink] (-3.3,-1.89)--(3.3,-1.89) node[right] {$u_1$};
\draw[->,navyink] (-3.55,-1.62)--(-3.55,1.62) node[above] {$u_2$};
\node at (0,-2.34) {$P=3$ axial slots};
\end{scope}
\begin{scope}[shift={(4,0)},x=1.89cm,y=1.89cm]
\node[navyink] at (0,1.50) {\textbf{(b)} Projection onto $(x,v)$};
\path[fill=glow,draw=navyink,even odd rule,thick] (0,0) circle(1) (0,0) circle(.065);
\draw[->,navyink] (-1.1,0)--(1.13,0) node[right] {$x$};
\draw[->,navyink] (0,-1.1)--(0,1.14) node[anchor=south west,inner sep=1pt] {$v$};
\foreach \sg in {-1,1}{
 \begin{scope}[shift={({.426272*\sg},0)}]
 \draw[seagreen,thick,fill=seagreen!17] (-.32,-.384) --(-.32,.384)
 arc[start angle=180,end angle=0,radius=.32] --(.32,-.384)
 arc[start angle=0,end angle=-180,radius=.32]--cycle;
 \draw[seagreen,thick] (0,-.384)--(0,.384);
 \fill[seagreen] (0,.384) circle(.023) (0,-.384) circle(.023);
 \end{scope}
}
\draw[oxide,dashed] (0,0)--(.426272,.384);
\draw[oxide,thick,->] (.426272,.384)--(.664028,.59816);
\draw[oxide,thin] (.565,.509)--(.89,.85) node[right] {$rs$};
\node at (0,-1.238) {Two positions per slot};
\end{scope}
\end{tikzpicture}
\caption{Cyclic packing with enlarged gaps.
The two copies in each slot share the long projection.
The transverse segments have half-length $Ars$.}\label{fig:splits}
\end{figure}

\medskip
\noindent\textit{Step 3. Construction of the transverse hypersurface.}
Set $\rho=\Delta s/(2J_*+3)$ and take $s>0$ so small that $(2+\Delta)s<(1-\beta)L_d/2$ and $\rho\beta^{J_*}>2\pi Ps^2$.
For $0<\eta<1$ choose a smooth even convex function $f_\eta$ vanishing on $[-\eta,\eta]$, with $f_\eta'>0$ on $(\eta,\infty)$ and $f_\eta(1)=1$.
For $d\geq2$ set
\[
 K=\left\{(\widehat u,v):
 \sum_{i=2}^d f_{\beta/\beta'}(u_i/(\beta'L_i))+
 \left(\frac{v+As}{\Delta s}\right)^2\leq1\right\},
 \qquad Y=\partial(K+(1+\Delta)s\,\overline B_1^d).
\]
On $\partial K$ at least one summand is positive and has nonzero derivative in its own coordinate.
Thus $\partial K$ is smooth, and radial projection from $(0,-As)$ gives a diffeomorphism onto $\mathbb{S}^{d-1}$.
For $\xi\in\partial K$ with outer normal $n_\xi$ and $t=(1+\Delta)s+w>0$, convexity gives $\operatorname{proj}_K(\xi+tn_\xi)=\xi$ and $1+t\kappa_i\geq1$ for each principal curvature.
Thus the normal coordinates about $Y$ are embedded for $|w|<(1+\Delta)s$.

Over $|u_i|\leq\beta L_i$ ($i\geq2$), the two sheets are flat at $v=-As\pm(1+2\Delta)s=0,-2As$.
For $x^2+w^2\leq s^2$,
\[
 |u_i|\leq\beta'L_i+(2+\Delta)s<L_i,\qquad
 (x,v+As)=(0,y_v+As)+(x,w\nu_y^v)\in\mathcal{K}_s
\]
since $|y_v+As|\leq As$, $|\nu_y^v|\leq1$.
The transverse inclusion also holds for $d=1$.

\medskip
\noindent\textit{Step 4. Choice of the meridians.}
At depth $j$ set $b=s-j\rho$ and vary $a$ over $[(2j+1)\rho,(2j+2)\rho]$.
With $z$ centered at the node, let $\Gamma$ bound the smooth convex oval
\begin{equation}\label{eq:superellipse}
 f_{1-2\rho/s}\!\left(\frac{2R-a-b}{b-a}\right)+f_{\beta'}(z/\ell)<1 .
\end{equation}
Since $b-a<s$, both summands vanish on $[a+\rho,b-\rho]\times[-\beta'\ell,\beta'\ell]$.
By Step~1 this rectangle contains each closed axial child, since the inner radius increases and the outer radius decreases by at least $\rho$.
Moreover, $a+\rho\leq\Delta s<(1-\Delta)s\leq b-\rho$.
Rotation and product with $Y$ give smooth domains with connected boundary since $a>0$.

On the fixed normalized oval $R=a(1-q)+bq$, $z=\ell z'$, we have $\mathrm{d}\sigma^2=(b-a)^2\mathrm{d}q^2+\ell^2\mathrm{d}z'^2$.
Increasing $a$ by $\rho$ does not increase $\mathrm{d}\sigma$ and decreases $1/R$ by at least $\rho/(2s^2)$ on $q\leq1/2$.
By symmetry and convexity, the integral in~\eqref{eq:winding} decreases by at least
\[
 \frac{\rho\ell}{2s^2}\int_{q\leq1/2}|\mathrm{d}z'|
 =\frac{\rho\ell}{s^2}\geq\frac{\rho\beta^{J_*}}{Ps^2}>2\pi.
\]
Continuity therefore gives~\eqref{eq:winding} at each node without affecting the inclusions.

\medskip
\noindent\textit{Step 5. Placement of the leaves and matching of the boundary data.}
At each of the $P$ positions, measure $u'_1$ from the slot center and insert two copies of the root by setting
\[
 (u',x',v')=\big(r(u_d,u_1,\ldots,u_{d-1}),rx\pm(r+\Delta)s,r(v+As)\big).
\]
Then $|u'_1|\leq rL_d<\beta\ell$ and $|u'_i|\leq rL_{i-1}<\beta L_i$ for $i\geq2$.
By~\eqref{eq:interior}, $|v'|<s$, so $w=v'$ on the upper flat sheet $y=(\widehat u',0)$ (by convention for $d=1$).
Thus~\eqref{eq:interior} and Step~4 place both disjoint closures inside the parent.
If $B$ is odd, remove one of the $2P=B+1$ leaves and replace its parent by the remaining child.
Since $P\geq2$, the root is unchanged.

Removing the closed children from a parent or all closed leaves from $D$ preserves connectedness.
One can reroute any transverse path through disjoint connected exterior collars.

Fix coordinates on each interface and transport those of the root to the leaves by the similarities.
Write $J(y,w)=\det_{T_yY}(I+w\,\mathrm{d}\nu_y)$ and set $\kappa=r^{n-2}$ on the leaves and $\kappa=1$ elsewhere.
On both sides of a given face prescribe
\begin{equation}\label{eq:face-data}
 \mathrm{d}\mu=\frac{\mathrm{d}\theta\,\mathrm{d}\alpha}{(2\pi)^2}
       \frac{\mathrm{d}\sigma_Y}{|Y|},
 \qquad h_\Gamma=\frac{\kappa}{(2\pi)^2\sqrt2\,mR\,|Y|\,J(y,R\sin\theta)} .
\end{equation}
Under $S_i$, the quantities $R,\mathrm{d}\sigma,w,|Y|$ scale by $r,r,r,r^{n-3}$, respectively, and $\mathrm{d}\nu$ by $r^{-1}$ up to conjugation.
Thus $m,J$ and both angles are invariant, and normalization of the surface measure gives $\mu_i=(S_i)_*\mu_0$.
Since $R|Y|$ scales by $r^{n-2}$, the factor $\kappa$ gives $h_{\Gamma_i}\circ S_i=h_{\Gamma_0}$ as required in~\eqref{eq:trace-local}.
\end{proof}

\section{Construction of the potentials}\label{sec:core}

At each binary split in Proposition~\ref{prop:packing}, we construct two potentials for a common matrix conductivity on the \emph{core} left after removing a collar from each face.

Let $C$ be a compact connected smooth $n$-manifold with three boundary components $\Sigma_i=\mathbb{T}^2\times Y_i$, $i=0,-,+$, and product collars.
Each $(Y_i,g_i)$ is closed and connected of dimension $n-3$.
For $n=3$ we take $Y_i$ to be a point and omit the fiber terms.
Fix a smooth density equal to $\mathrm{d}t\,\mathrm{d}\mu_i$ on each collar, where $t$ increases outward and $\mu_i$ is the product of Haar probability and normalized $g_i$-volume as in~\eqref{eq:face-data}.
The energy form $A$ acts on covectors relative to this density.
In local divergence equations we absorb the density and coordinate Jacobians into the coefficients and sources.

\begin{proposition}\label{prop:core}
Fix $\kappa_i>0$ and $m_{\Sigma_i},k_i\in\mathbb{N}_{>0}$.
Let $q^1,q^2\in\mathbb{R}^3$ be linearly independent with $\sum_i q_i^j=0$ for $j=1,2$.
For $n\geq4$ set $\Lambda_i=2/\lambda_1(-\Delta_{g_i})$, using the first positive eigenvalue.
Extend $C$ by a finite cylinder at each end.
On the resulting manifold there exist a smooth real symmetric positive definite form $A$ and two smooth $A$-harmonic functions $U_1,U_2$ such that $U_j$ has total outward flux $q_i^j$ through end $i$.

On each end an invertible affine change $(U_1,U_2)\mapsto(u,v)$ normalizes the fluxes to $(\kappa_i,0)$.
Write $m=m_{\Sigma_i}$ and suppress the index $i$.
Set $(X,Z)=(\theta+m\alpha,\theta-m\alpha)$.
On an open band about $t=t_a$ we have
\begin{equation}\label{eq:core-exit}
\begin{aligned}
 u&=t,\qquad v=v_{k,t_a}:=\mathrm{e}^{-k(t-t_a)}(\cos kX+\cos kZ),\\
 A(\mathrm{d}f,\mathrm{d}f)&=\kappa\bigl(|f_t|^2+|f_X|^2+|f_Z|^2+\Lambda|\mathrm{d}_\omega f|_{g^{-1}}^2\bigr),
 \qquad \omega\in Y .
\end{aligned}
\end{equation}
In any fixed smooth metric the smaller singular value satisfies
\begin{equation}\label{eq:core-sublevel}
 s=\sigma_{\min}(D(U_1,U_2)),\qquad |\{s<\eta\}|\lesssim\eta^2\quad(0<\eta<1).
\end{equation}
\end{proposition}

For $p<2$,~\eqref{eq:core-sublevel} gives the integrability of $s^{-p}$ needed to apply Proposition~\ref{prop:scalar}.

\subsection{Auxiliary ends and interior perturbations}

\noindent\textit{Step 1. Prescribed fluxes.}
Attach $[0,\infty)\times\Sigma_i$ with energy form $\kappa_i\operatorname{diag}(I_3,\Lambda_i g_i^{-1})$ in $(t,\theta,\alpha,\omega)$ and extend the form smoothly and elliptically over $C$.
Set $P_i=(-\partial_\theta^2-\partial_\alpha^2-\Lambda_i\Delta_{g_i})^{1/2}$.
For $q=q^1,q^2$ solve on $H^1(C)/\mathbb{R}$
\[
 \mathcal{B}_A(U,h):=\int_C A(\mathrm{d}U,\mathrm{d}h)
 +\sum_i\kappa_i\langle P_iU,h\rangle_{\Sigma_i}
 =\sum_i q_i\int_{\Sigma_i} h\,\mathrm{d}\mu_i .
\]
The right side annihilates constants since $\sum_iq_i=0$.
Each $P_i:H^{1/2}\to H^{-1/2}$ is bounded and nonnegative.
The trace and Poincar\'e inequalities give boundedness and coercivity on the quotient, so Lax--Milgram yields a unique solution modulo constants.
The cylindrical extension $U(t)=tq_i/\kappa_i+\mathrm{e}^{-tP_i}U(0)$ satisfies $\kappa_i(U_t+P_iU)=q_i$~\cite[Section~4]{openai2026nonuniqueness}.
Thus the conormal derivatives match, interior regularity gives smoothness, and the same variational identity holds on every finite truncation.

Since $q^1,q^2$ span the zero-sum plane, the slope vector on each end is nonzero.
Normalize it to $(1,0)^\top$ and subtract the constant terms to obtain $u,v$.
By the choice of $\Lambda_i$, the first positive eigenvalue of $P_i$ is one and the next is at least $\sqrt2$.
Spectral expansion gives, on unit bands as $t\to\infty$ and for every fixed $j$,
\[
 (u,v)=(t,0)+\mathrm{e}^{-t}(f,g)+O_{C^j}(\mathrm{e}^{-\sqrt2\,t}),
 \qquad f,g\in\operatorname{span}\{\cos\theta,\sin\theta,\cos\alpha,\sin\alpha\}.
\]

\medskip
\noindent\textit{Step 2. First angular modes.}
Vary $A$ by smooth symmetric forms $H$ supported in a fixed interior ball of $C$.
The variational inverse and interior regularity give smooth dependence on finitely many parameters.
For any fixed linear combination $V$ of the solutions, differentiation gives $\mathcal{B}_A(\dot V,h)=-\int H(\mathrm{d}V,\mathrm{d}h)$.
Let $\ell$ extract either cosine coefficient on a terminal section of a finite truncation.
Solving $\mathcal{B}_A(Z,h)=\ell(h)$ gives $\ell(\dot v)=-\int H(\mathrm{d}v,\mathrm{d}Z)$.
Since $v$ has nonzero slope on another end, unique continuation~\cite{garofalo1987unique} gives a subball where $\mathrm{d}v\neq0$.
There $H\,\mathrm{d}v$ ranges over all test vector fields, since the first column of a symmetric matrix is arbitrary in a frame adapted to $\mathrm{d}v$.
If $\ell(\dot v)$ always vanished, unique continuation would make $Z$ constant, contradicting $\ell\neq0$.
Successive small perturbations make both cosine coefficients of $g$ nonzero on all three ends.

\medskip
\noindent\textit{Step 3. The sublevel estimate.}
Fix distant transition bands and truncate beyond them to obtain a compact manifold $N$.
For $x\in N^\circ$ and $\lambda\in\mathbb{S}^1$ put $F(x,\lambda)=\mathrm{d}V(x)$, where $V=\lambda_1U_1+\lambda_2U_2$.
The variations of $F$ span $T_x^*N$~\cite[v3, proof of Lemma~5.4]{chen2026revisiting}.
Indeed, suppose $b\in T_xN$ annihilates all variations.
For a test function $f$ with mean $\bar f$, define $G(f)=\mathrm{d}V_f(x)[b]$ by solving $\mathcal{B}_A(V_f,h)=\int_N(f-\bar f)h$.
Interior regularity makes $G$ a distribution.
For $L=-\operatorname{div}(A\,\mathrm{d})$ and $\psi\in C_c^\infty(N^\circ)$ we have
\[
 G(L\psi)=\mathrm{d}\psi(x)[b],\qquad
 G(\operatorname{div}(H\,\mathrm{d}V))=\mathrm{d}\dot V(x)[b]=0 .
\]
Since $V$ has nonzero slope on some end, the argument of Step~2 gives $\mathrm{d}G=0$ on a subball away from $x$.
Unique continuation for $LG=0$ makes $G$ constant on $N^\circ\setminus\{x\}$.
After subtracting this constant, $G$ is supported at $x$.
If $G\neq0$, applying $L$ raises its order by two because the elliptic principal symbol multiplies its highest order polynomial.
Since $LG$ has order at most one, $G=0$ and $b=0$.

On a smaller compact truncation containing the bands, compactness in $(x,\lambda)$ gives finitely many variations that still span for small parameters.
By Sard's theorem applied to the projection of the joint zero set, arbitrarily small perturbations make $F$ transverse to zero while preserving the six nonzero coefficients.

Near each zero the $n$ components of $F$ form part of a coordinate system, giving sublevel volume $O(\eta^n)$ by a finite cover.
If $s(x)=\min_\lambda|F(x,\lambda)|<\eta$, boundedness of $\partial_\lambda F$ gives an arc of length at least $c\eta$ where $|F|<2\eta$.
Fubini's theorem therefore gives
\[
 \eta|\{s<\eta\}|\lesssim|\{|F|<2\eta\}|\lesssim\eta^n ,
\]
which proves~\eqref{eq:core-sublevel} since $n\geq3$.

\subsection{Symmetric corrections}

To keep both potentials harmonic during interpolation, we correct the energy form by a compactly supported symmetric matrix density $H$.
For a pair $u,v$ on $D$ set
\[
 \mathcal{D}H=(\operatorname{div}(H\,\mathrm{d}u),\operatorname{div}(H\,\mathrm{d}v)),
 \qquad \mathcal{M}_D(R)=\int_D(R^1,R^2,vR^1-uR^2).
\]
Integration by parts and symmetry give $\mathcal{M}_D(\mathcal{D}H)=0$.

Suppose $D$ is connected and $\mathrm{d}u\wedge\mathrm{d}v\neq0$ throughout $D$.
For smooth compactly supported $R$, the moment condition $\mathcal{M}_D(R)=0$ suffices to solve $\mathcal{D}H=R$ with $H$ smooth, symmetric and compactly supported~\cite[v3, proof of Lemma~5.4]{chen2026revisiting}.
First let $D$ be a coordinate box with $x_1=u$, $x_2=v$.
The Bogovski\u{\i} operator~\cite[Corollaries~3.3--3.4 and Remark~3.5]{costabel2010bogovskii} gives smooth compactly supported vector fields satisfying
\[
 \operatorname{div}P=R^1,\qquad \operatorname{div}Q=R^2,\qquad
 \operatorname{div}W=Q_1-P_2 .
\]
The last source has integral $\int(vR^1-uR^2)=0$.
Take the first two columns of $H$ to be
\[
 P+e_2\operatorname{div}W-\partial_2W,\qquad
 Q-e_1\partial_2W_2+e_2\partial_1W_2 .
\]
The corrections are divergence free and both mixed entries equal $Q_1-\partial_2W_2$.
Complete $H$ by symmetry with zero remaining block.
For $r>n$, the $W^{1,r}$ bounds for $P,Q$ and the $W^{2,r}$ bound for $W$ give $\|H\|_{C^0}\lesssim\|R\|_{C^1}$ by Sobolev embedding.

In general, split $R$ by a partition of unity over finitely many boxes with connected overlap graph.
On each overlap the moments of test pairs span $\mathbb{R}^3$, since $a+cv=b-cu=0$ there implies $a=b=c=0$.
Starting at the leaves of a spanning tree, cancel each child's moments by subtracting a linear combination of three such pairs and adding it to the parent.
The root then has zero moments, so the local solutions sum to a solution on $D$.
For sources in a fixed compact set, take the boxes inside larger charts and keep the cutoff and test supports in their interiors.
The inverse chart bounds and invertibility of the moment matrices persist under small $C^2$ perturbations of $u,v$, giving a uniform estimate.

\begin{lemma}\label{lem:core-band}
Let $I$ be a bounded open interval and $J\Subset I$ a nondegenerate closed interval.
On $D=I\times\mathbb{T}^2\times Y$ with coordinates $(a,x,y,\omega)$ let $u=a$ and let $v$ be smooth with
\[
 \|v-\mathrm{e}^{-a}(\cos x+c\cos y)\|_{C^4}\ll1,\qquad 0\leq c\leq C_* .
\]
For smooth $R$ supported in $\{a\in J\}$,
\begin{equation}\label{eq:core-moments}
 \mathcal{M}_D(R)=0
 \quad\Longrightarrow\quad \mathcal{D}H=R,\qquad \|H\|_{C^0}\lesssim\|R\|_{C^2}
\end{equation}
for some smooth compactly supported symmetric $H$.
The smallness threshold and bound are uniform in $c$.
\end{lemma}

\begin{proof}
Use the product density $\mathrm{d}a\,\mathrm{d}x\,\mathrm{d}y\,\mathrm{d}\mu_Y$ with normalized fiber volume.
Since $|v_{xx}|\gtrsim1$ near $x=0,\pi$ and $|v_x|\gtrsim1$ elsewhere, $v_x$ vanishes on two uniformly $C^3$ graphs $x=X_j(a,y,\omega)$.
Near either graph set $z=x-X_j$, so the Jacobian is one and $|v_z/z|\gtrsim1$.
For $b\in C_c^\infty(J^\circ)$ use only the symmetric $a,z$ block
\[
 H^{aa}=0,\qquad H^{az}=B=b(a)+\int_0^z R^1\,\mathrm{d}r,\qquad
 H^{zz}=\frac{\int_0^z[R^2-\partial_a(Bv_z)-\partial_z(Bv_a)]\,\mathrm{d}r}{v_z},
\]
with integrands evaluated at $z=r$.
Differentiation gives $\mathcal{D}H=R$.
Dividing numerator and denominator by $z$ gives smooth segment averages and $\|H\|_{C^1}\lesssim\|R\|_{C^2}+\|b\|_{C^2}$.
For a cutoff $\eta(z)$ supported in the chart and equal to one near zero,
\[
 R-\mathcal{D}(\eta H)
 =(1-\eta)R-\bigl(H(\mathrm{d}\eta,\mathrm{d}u),H(\mathrm{d}\eta,\mathrm{d}v)\bigr).
\]
Thus for the sum $H_0$ of the two pulled-back blocks $\eta H$, the residual $R-\mathcal{D}H_0$ vanishes near both graphs and satisfies the same $C^1$ bound.

The graphs separate two connected strips.
Set $b=0$ for the graph near $\pi$.
At the other graph the two fluxes in the positive $z$ direction are $b,bv_a$.
Integration by parts on either strip $D'$ gives
\[
 \mathcal{M}_{D'}(\mathcal{D}H_0)
 =\pm\int b(a)(1,v_a,v-av_a)|_{z=0}\,\mathrm{d}a\,\mathrm{d}y\,\mathrm{d}\mu_Y .
\]
For the model, the average of this vector over $y,\omega$ is $(1,-\mathrm{e}^{-a},(1+a)\mathrm{e}^{-a})$, independently of $c$.
Its Wronskian is $-\mathrm{e}^{-2a}$, so three fixed bumps in $J^\circ$ give a uniformly invertible moment matrix even after perturbation.
Choose their linear combination $b$ with coefficients $O(\|R\|_{C^0})$ to match $\mathcal{M}_{D'}(R)$ on one strip and hence on both.
On each strip the residual has zero moments and support in a fixed compact subset of a connected product strip where $|v_x|\gtrsim1$.
Applying the preceding construction there and adding the corrections to $H_0$ gives~\eqref{eq:core-moments}.
Compactness of $[0,C_*]$ makes the bound uniform.
\end{proof}

\subsection{Matching the exit waves}\label{sec:exit-waves}

\begin{proof}[Completion of the proof of Proposition~\ref{prop:core}]
\textit{Step 1. Removal of higher modes.}
On each end center a band $[-2,2]\times\Sigma_i$ at distance $T$ and recenter $u$.
Divide $v$ by its first $\theta$-amplitude at the new origin and translate the angles to obtain
\[
 (u,v)=\bigl(t,\mathrm{e}^{-t}(\cos\theta+c\cos\alpha)\bigr)
       +O_{C^j}(\mathrm{e}^{-(\sqrt2-1)T}),\qquad c\asymp1 .
\]
Here $c$ is the ratio of the first amplitudes.
Choose $T$ large once both modes are nonzero, then take the transversality perturbation small enough to keep both amplitudes comparable to $\mathrm{e}^{-T}$ before normalization.
Extend the angular translations smoothly to the identity near the core, transporting the fields and energy together.

Interpolate in $t$ from the original pair for $t\leq-1/2$ to the model for $t\geq1/2$.
The error $R=-\mathcal{D}A$ is small in $C^2$.
The first two moments vanish because the mean slopes agree.
By symmetry the third equals the left endpoint value of $\kappa_i\int_{\Sigma_i}(vu_t-uv_t)\,\mathrm{d}\mu_i$ minus the right.
For the model this integral vanishes by angular averaging.
On the original end it is constant by self-adjointness of the angular operator and zero by decay.

Since $u_t$ is close to one, the coordinate $a=u$ covers the band $|a|<1$.
The transformed source densities retain their moments and are supported in $|a|\leq3/4$.
Taking $j$ sufficiently large ensures the required $C^4$ closeness in the new coordinates.
Apply Lemma~\ref{lem:core-band} with $(x,y)=(\theta,\alpha)$ and pull back the correction.
For large $T$, $A+H$ remains positive definite and makes both fields harmonic.
Moreover, $s\gtrsim|\mathrm{d}a\wedge\mathrm{d}v|\gtrsim|(v_x,v_y)|$ since the larger singular value is bounded.
The four angular critical points remain nondegenerate under small $C^2$ perturbations since $c\asymp1$, giving~\eqref{eq:core-sublevel}.

\medskip
\noindent\textit{Step 2. Adjustment of decay rates.}
The potentials now depend only on $t$ and the angles.
Keep the fiber block fixed and suppress $\kappa_i$.
For independent integral linear phases $P,Q$, the pair $u=t$, $v=f(t)\cos P+g(t)\cos Q$ with $f,g>0$ is harmonic for $\operatorname{diag}(1,B(t))$ if, in the coframe $\mathrm{d}P,\mathrm{d}Q$,
\[
 B_{11}=f''/f=p_f^2-p_f',\qquad B_{22}=g''/g=p_g^2-p_g',
 \qquad p_f=-f'/f,\quad p_g=-g'/g .
\]
The mixed angular derivative vanishes.
Join positive constant rates slowly to keep $B_{11},B_{22}>0$ and interpolate $B_{12}/\sqrt{B_{11}B_{22}}$ in $(-1,1)$.
Since $\Delta\log(g/f)=\int(p_f-p_g)\,\mathrm{d}t$, two intervals of adjustable length with opposite rate differences realize any amplitude ratio.
At critical points the angular Hessians are $\operatorname{diag}(\pm f,\pm g)$, giving~\eqref{eq:core-sublevel} on each finite band.

\medskip
\noindent\textit{Step 3. Replacement of angular modes.}
Fix $\ell,\ell'\in\mathbb{Z}^2$ with $\ell_2\ell'_2\neq0$.
By Step~2 and normalization, start on a fixed band with $A=I$ in $(t,x,y)$, $u=t$ and
\[
 v=\mathrm{e}^{-t}\cos x+\epsilon\,\mathrm{e}^{-|\ell|t}\cos(\ell_1x+\ell_2y).
\]
Interpolate the second wave to its counterpart with frequency $\ell'$ by a cutoff in $t$.
Add a linear combination of $\sin x,\cos x,\sin y,\cos y$ times an interior bump in $t$ positive throughout the transition.
Where the bump is positive the parameter derivatives of $(v_x,v_y)$ span $\mathbb{R}^2$.
Elsewhere the endpoint waves have nondegenerate angular critical points.
By Sard's theorem we can choose coefficients of size at most $\epsilon$ that make $(v_x,v_y)$ transverse to zero in $(t,x,y)$, giving sublevel volume $O_\epsilon(\eta^2)$.

The compactly supported error $(0,-\Delta v)$ is $O_{C^2}(\epsilon)$ for fixed frequencies.
All moments vanish since $v$ has zero angular mean.
Lemma~\ref{lem:core-band} with $a=t$, $c=0$ and $Y$ a point gives a correction of size $O(\epsilon)$ without changing the potentials.
For small $\epsilon$ the form remains positive definite.

Before each of the following replacements, use Step~2 to make $\cos x$ dominant and the angular form the identity in $(x,y)$.
\[
 \begin{array}{c|c|c}
 (x,y)&\text{incoming phase}&\text{outgoing phase}\\ \hline
 (\theta,\alpha)&\alpha&kX=k\theta+km\alpha\\
 (kX,\theta)&\theta&kZ=2k\theta-kX .
 \end{array}
\]
For the second replacement compose the fields on the auxiliary torus with $\Xi(t,\theta,\alpha)=(t,kX,\theta)$ and pull back its matrix $A'$ as $(D\Xi)^{-1}(A'\circ\Xi)(D\Xi)^{-\top}$.
The constant Jacobian $|\det D\Xi|=km$ cancels on each sheet, and a partition of unity gives the equation for arbitrary tests.
The time flux pulls back by composition with unchanged mean since $\Xi$ preserves Haar probability.
The intervening adjustment ends at the pulled-back identity with rates $(1,1)$.
After the second replacement, Step~2 gives rates $(k,k)$, equal amplitudes and the identity in the coframe $\mathrm{d}X,\mathrm{d}Z$.

Fit each cylinder into the prescribed length by a smooth change of time $\tilde t=\varphi(t)$ with $\varphi'>0$ and $\varphi'=1$ near both ends.
For $D_\varphi=\operatorname{diag}(\varphi',I)$, the transported form is $\widetilde A(\tilde t,\cdot)=D_\varphi A(t,\cdot)D_\varphi^\top/\varphi'$.
The factors $\varphi'$ cancel in the normal flux.
Translating $u$ and rescaling $v$ gives~\eqref{eq:core-exit} on an open band with fluxes $(\kappa_i,0)$.
Undoing the affine changes restores the prescribed fluxes.
Finite coverings and fixed coordinate and affine changes preserve the sublevel estimates up to constants, so summing over the bands and the core gives~\eqref{eq:core-sublevel}.
\end{proof}

\subsection{Boundary collars}\label{sec:tail}\label{sec:collar-coordinates}

Use the normal coordinates of Subsection~\ref{sec:geometry} and write $\mathrm{d}\vartheta=(2\pi)^{-2}\,\mathrm{d}\theta\,\mathrm{d}\alpha$.
On either side of the meridian $\Gamma$ put $d=T-t=\sqrt2\,\operatorname{dist}((R,z),\Gamma)/R_b$, where $R_b$ is the radius of the nearest point on $\Gamma$.
Extend $\alpha$ from~\eqref{eq:winding} along the flow $\partial_d(R,z)=\nabla d/|\nabla d|^2$.
The flow is well defined in a thin collar since $|\nabla d|=\sqrt2/R$ on $\Gamma$.
The $\alpha$ coordinate vector is tangent to each level of $d$ and hence orthogonal to the flow.
The lengths $V,H$ of the $t,\alpha$ coordinate vectors satisfy $(V,H)=(R/\sqrt2,mR)$ at $t=T$.

Write $\xi=(t,\theta,\alpha)$ and $B_y=I+w\,\mathrm{d}\nu_y$.
In $(\xi,y)$, using orthonormal frames on $Y$, the Euclidean metric and volume are
\begin{equation}\label{eq:tail-metric}
 G_{\mathrm E}=\operatorname{diag}(V^2,R^2,H^2)\oplus B_y^\top B_y,\qquad
 \mathrm{d}V_{\mathrm E}=(2\pi)^2|Y|JVRH\,\mathrm{d}t\,\mathrm{d}\mu .
\end{equation}
Choose a scalar reference conductivity $h_n$ so that the coefficient of $|f_t|^2$ in the energy relative to $\mathrm{d}t\,\mathrm{d}\mu$ is $\kappa$.
By~\eqref{eq:tail-metric} the resulting form is $\kappa V^2G_{\mathrm E}^{-1}$ with first block $\kappa A_{\mathrm g}$, where
\begin{equation}\label{eq:tail-push}
 h_n=\frac{\kappa V}{(2\pi)^2|Y|JRH},\qquad
 A_{\mathrm g}=\operatorname{diag}(1,V^2/R^2,V^2/H^2).
\end{equation}

The phases $\Theta=(X,Z)$ define a $2m$-sheeted covering preserving Haar probability.
On the original torus the period lattice in these coordinates is generated by $2\pi(1,1)$ and $2\pi m(1,-1)$.
For a three-dimensional form $A$ relative to $\mathrm{d}t\,\mathrm{d}\vartheta$ in the $\xi$ coordinates, put $P=D_{(\theta,\alpha)}\Theta$ and write $\widehat A=(1\oplus P)A(1\oplus P)^\top$.
Then $\widehat A_{\mathrm g}=\operatorname{diag}(1,S_{\mathrm g})$, where $S_{\mathrm g}=V^2P\operatorname{diag}(R^{-2},H^{-2})P^\top$.
The boundary values of $V,H$ give $S_{\mathrm g}=I+O(d)$, also after any fixed number of angular derivatives by smoothness.

Fix $1<p<2$ and set $\lambda=1/5$, $b=(2-p)/5$, $K=2^\tau$ with $d=K^{-b}$.
Write $K_j=2^j$ and $I_j=\{j\leq\tau\leq j+1\}$.

\begin{proposition}\label{prop:collar}
On either side of $\Gamma$, choose any sufficiently large integer $J_0$ and set $\tau(t_a)=J_0-3$, $k_a=2^{J_0}$.
There exist a real symmetric matrix $\widehat A\asymp I$ with $\widehat A e_1=e_1$ and two real Lipschitz $A$-harmonic functions $t,v$, all smooth for $t_a<t<T$.
We have $(v,\nabla v)\to0$ uniformly as $t\to T$ and, on an open entrance band,
\begin{equation}\label{eq:tail-entrance}
 \widehat A=I,\qquad v=v_{k_a,t_a}.
\end{equation}
There exist a smooth function $0<a\leq1$ tending uniformly to zero at $T$ and a locally Lipschitz function $\mathfrak{B}>0$ with $|\partial\log\mathfrak{B}|\lesssim K$ such that, on $I_j$ for all sufficiently large $j$ and every $l\geq0$,
\begin{equation}\label{eq:tail-shape}
 |\partial^l v|\lesssim_l K^l\mathfrak{B},\qquad
 |\partial^l a|+|\partial^l(\widehat A-\widehat A_{\mathrm g})|\lesssim_l K^l a .
\end{equation}
Moreover, with $0^{-p}=+\infty$,
\begin{equation}\label{eq:tail-budget}
 \omega=\frac{|\nabla_\Theta v|}{K\mathfrak{B}},\qquad
 \int_{t_a}^T\!\!\int_{\mathbb{T}^2}
 K^pa^{p\lambda}(1+\omega^{-p})\,\mathrm{d}\vartheta\,\mathrm{d}t<\infty .
\end{equation}
\end{proposition}

We prove Proposition~\ref{prop:collar} in Appendix~\ref{app:packets}.

\begin{proposition}\label{prop:tail}
For $\kappa,\Lambda>0$ there is a real symmetric matrix $A_n\asymp I$ on the physical collar, smooth in the interior, for which $U_1=t$ and $U_2=v$ are Lipschitz and $A_n$-harmonic.
They satisfy~\eqref{eq:core-exit} with $k=k_a$ on the entrance band and have terminal values $(T,0)$ and outgoing currents $(\kappa\,\mathrm{d}\mu,0)$.
For $c_n=\operatorname{Tr}A_n/n$ and every $l\geq0$, near $T$ we have
\begin{equation}\label{eq:tail-physical}
 |\partial^l(c_n-h_n)|+|\partial^l(A_n/c_n-I)|\lesssim_l K^l a .
\end{equation}
In particular,
\begin{equation}\label{eq:tail-trace}
 c_n\in W^{1,p}\ \text{on the collar},\qquad \operatorname{tr}_{t=T}c_n=h_\Gamma .
\end{equation}
\end{proposition}

\begin{proof}
Relative to $\mathrm{d}t\,\mathrm{d}\mu$, prescribe the energy form of $A_n$ by
\begin{equation}\label{eq:tail-block}
 \kappa(A\oplus L),\qquad
 L=\begin{cases}
 \Lambda I & \text{on the entrance band},\\
 V^2 B_y^{-1}B_y^{-\top} & \text{near }T .
 \end{cases}
\end{equation}
Interpolate the fiber blocks by a smooth convex combination.
Uniform ellipticity follows from~\eqref{eq:tail-metric}, and~\eqref{eq:tail-entrance} gives the entrance data.
Since the potentials are independent of $y$, only the first block enters the weak equations.
Integrating by parts up to $T-\delta$ at fixed $y$ and averaging over $Y$ gives flux density $\kappa(1,v_t)$ relative to $\mu$, since $Ae_1=e_1$.
Uniform convergence $v_t\to0$ and density give the asserted currents for all $H^1$ tests.

Near $T$, replacing $A$ by $A_{\mathrm g}$ in~\eqref{eq:tail-block} gives $\kappa V^2G_{\mathrm E}^{-1}$, hence $h_n I$ in Euclidean coordinates.
The smooth coordinate change and~\eqref{eq:tail-shape} give $|\partial^l(A_n-h_n I)|\lesssim_l K^l a$, which implies~\eqref{eq:tail-physical} by ellipticity.
In particular, $c_n-h_n\to0$ uniformly.
Since $0<a\leq1$ and $\lambda=1/5$,~\eqref{eq:tail-budget} gives $|\nabla(c_n-h_n)|^p\lesssim K^pa^{p\lambda}\in L^1$.
Hence $c_n\in W^{1,p}$ with the same trace as $h_n$.
Substitution of $(V,H)=(R/\sqrt2,mR)$ in~\eqref{eq:tail-push} at $T$ gives~\eqref{eq:tail-trace} by~\eqref{eq:face-data}.
\end{proof}

\section{Construction of a scalar conductivity}\label{sec:scalar}

We remove the anisotropy in two stages, preserving both currents throughout.

\subsection{Scalar reduction}\label{sec:scalar-hypotheses}
Let $M\subset\mathbb{R}^n$ be a smooth bounded domain, $n\geq3$, and let $A=A^\top\in C^\infty(M)$ be uniformly elliptic.
For $U_1,U_2\in W^{1,\infty}(M)\cap C^\infty(M)$ set
\[
 V=\{y\in M:\operatorname{rank}D(U_1,U_2)(y)=2\},\qquad
 c_A=\operatorname{Tr}(A)/n,\qquad H_A=A/c_A-I.
\]
Assume $|M\setminus V|=0$. Fix $1<p<2$ and $\lambda=1/5$.
Suppose $R,a:V\to(0,1]$ satisfy the following conditions.
\begin{enumerate}[label=\textup{(\roman*)},ref=(\roman*)]
\item The zero extension of $R$ is Lipschitz.
For $y\in V$, the ball $B(y,4R(y))$ lies in $V$ and admits a chart $Y$ whose first two components are an invertible affine transformation of $(U_1,U_2)$.
The map $z\mapsto Y(y+R(y)z)$ and its inverse have uniformly bounded derivatives of each positive order.
\item The function $a\in C^\infty(V)$ tends uniformly to zero at $\partial M$ and satisfies
\[
 R^j\bigl(|D^ja|+|D^jH_A|+a|D^jA|\bigr)\lesssim_j a
 \qquad(j\geq0).
\]
\item\label{eq:sc-integral} The scales satisfy $a^\lambda/R\in L^p(V)$.
\end{enumerate}

\begin{proposition}\label{prop:scalar}
There exist a bi-Lipschitz homeomorphism $X$ of $\mathbb{R}^n$ fixing $V^c$ pointwise and a uniformly elliptic scalar conductivity $b$ on $M$ such that, for $i=1,2$ and $\psi\in H^1(M)$,
\begin{align}
 \int_M b\nabla(U_i\circ X^{-1})\cdot\nabla\psi\,\mathrm{d}x
 &=\int_M A\nabla U_i\cdot\nabla(\psi\circ X)\,\mathrm{d}y,\label{eq:sc-pair}\\
 b-c_A&\in W^{1,p}_0(M).\label{eq:sc-sob}
\end{align}
\end{proposition}

Since $X$ fixes $\partial M$, composition with $X$ preserves traces by density and the Sobolev change of variables~\cite[Proposition~4.1.23 and Theorem~5.2.2]{weber2018sobolev}.
Hence~\eqref{eq:sc-pair} preserves both currents for $A$-harmonic $U_i$.

\subsection{Current-preserving perturbations}\label{sec:scalar-waves}
Starting from $(X,B)=(\mathrm{id},A)$, we add increments $(Z,T)$ that preserve both weak pairings and drive $H$ to zero, where
\[
 K_0=DX,\qquad C=\frac{K_0BK_0^{\top}}{\det K_0},\qquad
 c=\operatorname{Tr}(C)/n,\qquad H=C/c-I .
\]
Write $f=O_k(d;L)$ if $R^j|D^jf|\lesssim_j dL^j$ for $0\leq j\leq k$, $L\geq1$.
We omit $k$ for bounds at every fixed order.
After a fixed rescaling we may assume $\operatorname{Lip}(R)\leq1/2$.
For $c_0\ll1$ choose a maximal disjoint family $Q=B(y_Q,c_0R_Q)$, $R_Q=R(y_Q)$.
Then $5Q$ cover $V$ and $10Q$ have bounded overlap, since intersecting dilates $10Q,10Q'$ have radii within a factor of two.
Take a smooth partition of unity $\pi_Q=O(1;1)$ subordinate to $6Q$.

\medskip
\noindent\textit{A single wave.}
For smooth $\bar X,\bar c$ assume $\bar K=D\bar X$, $\det\bar K,\bar c>0$ and $\bar K^{\pm1},\bar c^{\pm1}=O(1;L)$.
Set
\[
 F=DZ\,\bar K^{-1},\qquad
 P=\frac{\bar K T\bar K^{\top}}{\bar c\det\bar K},\qquad
 \mathcal{L}(F,P)=F+F^{\top}+P .
\]
For a constant $\xi\neq0$ put $\nu=\xi/|\xi|$ and $\vartheta=\xi\cdot\bar X$.
Let $u,S=O(d;L)$ with $S=S^\top$, $S\nu=0$ and $R|\xi|\asymp N\geq L$ on their joint support.
For any fixed $m,k\geq1$ we construct $(Z,T)$ linearly in $(u,S)$, without enlarging the support, such that
\begin{align}
 (F,P)&=(u\otimes\nu,S)\cos\vartheta+E_c\cos\vartheta+E_s\sin\vartheta,\notag\\
 E_c&=O(d(L/N)^2;L),\qquad E_s=O(dL/N;L),\notag\\
 \mathcal{L}(F,P)&=(u\otimes\nu+\nu\otimes u+S)\cos\vartheta
           +O_k(d(L/N)^m;N),\label{eq:sc-wave}\\
 |Z|&\leq CRd/N,\qquad
 \int_M T\nabla U_i\cdot\nabla\psi\,\mathrm{d}y=0
        \quad(i=1,2,\ \psi\in H^1(M)).\notag
\end{align}
The same holds with sine and cosine interchanged.

Take $Z=|\xi|^{-1}u\sin\vartheta$.
For each $10Q$ meeting the support, use the chart $Y=Y_Q$ and set
\begin{align*}
 W&=\left(\frac{DY(\pi_Q\bar c\det\bar K\,
                   \bar K^{-1}S\bar K^{-\top})DY^{\top}}{|\det DY|}\right)
                  \circ Y^{-1},\\
 N_Q&=R_Q|\xi|,\qquad \phi=(\vartheta/N_Q)\circ Y^{-1},\\
 e&=\nabla_Y\phi,\quad |e|\asymp1,\quad We=0
       \quad(\nabla\vartheta=\bar K^\top\xi),\\
 D_{ia\,jb}&=W_{ij}e_a e_b-W_{aj}e_i e_b-W_{ib}e_a e_j+W_{ab}e_i e_j,\\
 T^Y_{ij}&=-\sum_{a,b=1}^n\partial_a\partial_b
   \left(\frac{D_{ia\,jb}}{N_Q^2|e|^4}\cos(N_Q\phi)\right),\\
 T&=\sum_Q|\det DY|(DY)^{-1}(T^Y\circ Y)(DY)^{-\top}.
\end{align*}
Symmetry of $D$ between pairs and antisymmetry within each pair make $T^Y$ symmetric and divergence free.
Since $T^Y$ has compact support in $Y(10Q)$ and $U_i\circ Y^{-1}$ is affine, integration by parts gives the last identity in~\eqref{eq:sc-wave}.
Bounded overlap and the estimates below justify summation.

The leading term is $W\cos(N_Q\phi)$ since $\sum_{a,b}D_{ia\,jb}e_ae_b=|e|^4W_{ij}$.
By (i), $R_Q^{2-n}|D_Y^jW|\lesssim_j dL^j$ and $|D_Y^je|\lesssim_j L^j$.
The pullback cancels $R_Q^{n-2}$.
Each derivative falling on an amplitude or on $e$ instead of the oscillation contributes $L/N$ and interchanges sine and cosine.
This also holds for $DZ$, giving the stated bounds on $E_c,E_s$.

To cancel the error in $\mathcal L$, decompose each symmetric amplitude $G$ as
\[
 G=u\otimes\nu+\nu\otimes u+S,\qquad
 u=G\nu-\tfrac12(\nu^\top G\nu)\nu,\qquad
 S=(I-\nu\nu^\top)G(I-\nu\nu^\top).
\]
Apply the construction to the negatives of the two error amplitudes.
Each pass preserves the pairings and gains at least one factor $L/N$.
Errors with the original trigonometric factor gain at least $(L/N)^2$.
After $m$ passes the residual amplitudes in $\mathcal L$ are $O(d(L/N)^m;L)$, which gives~\eqref{eq:sc-wave}.

\medskip
\noindent\textit{Frequency bands.}
Group the $\pi_Q$ by $l=\lfloor\log_2(N/R_Q)\rfloor$ and normalize the sums so that $\sum_l\psi_l^2=1$.
At most two adjacent bands overlap, with $\psi_l=O(1;1)$ and $2^l\asymp N/R$ on their supports.
For a fixed finite set of unit directions $\nu$, every nonzero sum or difference of overlapping frequencies $2^l\nu$ therefore has length comparable to $N/R$.
Write $[\,\cdot\,]_0$ for the zero mode, treating earlier waves as coefficients.

\subsection{Finite reduction}\label{sec:scalar-finite}
We first make $\|H\|_\infty\lesssim\delta_0$ for any small $\delta_0>0$ by prescribing the normalized inverse $\mathfrak n(C^{-1})$, where $\mathfrak n(D)=nD/\operatorname{Tr}D$.

\medskip
\noindent\textit{Rank-one decomposition.}
Identify $\mathbb{R}^n$ isometrically with $\mathbf1^\perp\subset\mathbb{R}^{n+1}$ and extend symmetric matrices $G$ by $G\mathbf1=0$, where $\mathbf1=(1,\ldots,1)$.
For $\nu_{ij}=(e_i-e_j)/\sqrt2$ and $P_\nu=\nu\nu^\top$, matching off-diagonal entries gives
\[
 G=\sum_{i<j}\ell_{\nu_{ij}}(G)P_{\nu_{ij}},\qquad
 \ell_{\nu_{ij}}(G)=-2G_{ij},\qquad \ell_{\nu_{ij}}(I)=2/(n+1).
\]
The coefficients are positive near $I$.
Congruence by the positive square root gives such a decomposition near any positive definite matrix.
On a compact family, a finite cover and a smooth partition with squares summing to one give fixed unit directions and coefficients that are squares of smooth functions.

Choose $\kappa_{\mathrm{red}}>0$ with $G_0=\mathfrak n(A^{-1})\geq2\kappa_{\mathrm{red}}I$.
Let $\eta$ be a smooth cutoff increasing from zero to one on $[1/2,1]$, constant outside, and equal to $\exp(-1/(t-1/2))$ just above $1/2$.
Put $\chi_0=\eta(a/\delta_0)$.
Decompose $G_0-\kappa_{\mathrm{red}}I$ as above, multiply the coefficients by $\chi_0^2$ and split each into equal small squares $\mu$.
Successive subtractions give
\[
 nI\geq G_0\geq G\geq G'=G-\mu P_\nu\geq
 (1-\chi_0^2)G_0+\chi_0^2\kappa_{\mathrm{red}}I\geq\kappa_{\mathrm{red}}I .
\]

\medskip
\noindent\textit{Realization of one subtraction.}
Set
\[
 d_0=\nu^\top C\nu,\qquad z=C\nu/d_0,\qquad D_0=C-d_0zz^\top,\qquad
 w^2=\mu\nu^\top(G')^{-1}\nu .
\]
Choose the smooth signed square root $w$ supplied by the decomposition of $\mu$.
For $f>0$ put $F_*=I+(f-1)z\nu^\top$ and $\beta=f^2/(1+w^2)-1$.
Since $D_0\nu=0$ and $\nu^\top z=1$, $\det F_*=f$ and the rank-one inverse formula gives
\begin{equation}\label{eq:sc-inverse}
 \left(\frac{F_*(C+\beta D_0)F_*^\top}{f}\right)^{-1}
 =\frac{1+w^2}{f}\left(C^{-1}-\frac{w^2}{1+w^2}\frac{P_\nu}{d_0}\right).
\end{equation}
As $w^2/(1+w^2)=\mu\nu^\top G^{-1}\nu$, the right-hand side equals $\alpha(1+w^2)G'/f$ if $C^{-1}=\alpha G$.
Thus the normalized target is independent of $f$.
Choose $f=1+\sqrt2\,w\sum_l\psi_l\cos(2^l\nu\cdot X)$.
Then $[f^2]_0=1+w^2$ and $[f-1]_0=[\beta]_0=0$.
All remaining frequencies are parallel to $\nu$ and have length comparable to $N/R$.
Since $D_0\nu=0$, apply~\eqref{eq:sc-wave} mode by mode with $m=1$, $(\bar X,\bar c)=(X,c)$ and targets $((f-1)z\nu^\top,\beta D_0/c)$.
The increments are supported in $\{a\geq\delta_0/2\}$.
With earlier frequencies fixed, all scaled derivatives of the amplitudes are bounded by (ii) and induction, so the realization error tends uniformly to zero as $N\to\infty$.

While $\mathfrak n(C^{-1})$ stays in a fixed compact neighborhood of the normalized targets in the positive definite cone, $|z|\lesssim1$ and $0\leq D_0\leq C$.
Since $|f-1||z|+|\beta|\lesssim\sqrt\mu$, a fixed subdivision independent of $\delta_0$ ensures $f>0$ and, for sufficiently accurate realization,
\[
 \|DZ K_0^{-1}\|_\infty\leq\tau_{\mathrm{red}}<1,\qquad
 -\tau_{\mathrm{red}}B\leq T\leq\tau_{\mathrm{red}}B .
\]
Thus $\det K_0>0$ and $K_0^{\pm1},B^{\pm1}$ remain uniformly bounded.
By smoothness in~\eqref{eq:sc-inverse}, the error $e=\|\mathfrak n(C^{-1})-\mathfrak n(G)\|_\infty$ satisfies $e_{\mathrm{new}}\lesssim e+\epsilon$ for realization error $\epsilon$.
Since $e=0$ initially and the number of steps is fixed, we can keep $e\leq\delta_0$ throughout.
The final normalized target is $I$ where $\chi_0=1$ and $I+O(\delta_0)$ elsewhere by (ii).
Hence $\|H\|_\infty\lesssim\delta_0$.

\subsection{Iterative reduction}\label{sec:scalar-quadratic}
For $r=z\cos\vartheta$ the identity
\[
 (I+rP_\nu)(I+2r(I-P_\nu))(I+rP_\nu)^\top=(1+2r)I+r^2P_\nu
\]
gives a scalar linear term and a quadratic term with zero mode $z^2P_\nu/2$.
Waves of size $\sqrt\delta$ reduce $H$ from order $\delta$ to order $\delta^q$.
For fixed $N_*\geq1$ set
\[
 \begin{aligned}
 q&=5/4,\quad \sigma=1/(2q)-\lambda=1/5,\quad
 \alpha=\sigma(q-1)=1/20,\quad k=16,\quad J=2,\\
 \delta&=\delta_i,\quad \delta'=\delta_{i+1}=\delta^q,\quad
 s_i=N_*\delta_i^{-\sigma},\quad N=s_{i+1},\quad \tau=s_i/N=\delta^\alpha .
 \end{aligned}
\]
We take $m=k$ in~\eqref{eq:sc-wave} and correct the zero mode $J$ times, since
\begin{equation}\label{eq:sc-balance}
 \sqrt\delta\,N=N_*(\delta')^\lambda,\qquad
 \sqrt\delta\,\tau^{16}=\delta\tau^6=\delta'\tau<\delta'<\delta\tau^4 .
\end{equation}
Besides uniform bounds on $K_0^{\pm1},B^{\pm1}$, we maintain
\begin{equation}\label{eq:sc-ind}
 K_0,B=O_k(1;s_i),\qquad H=O_k(\delta;s_i)
\end{equation}
with constants independent of $i,N_*$.

\medskip
\noindent\textit{Step 1. Smoothing and localization.}
For $h\geq0$ write $f\in\mathcal S_h(d)$ if
\[
 (R/N)^j|D^jf|\lesssim_j d\,\tau^{\min(h+j,k)}
 \qquad(j\geq0).
\]
Products add indices and multiply sizes. Smooth composition on compact ranges preserves $\mathcal S_0(1)$, and $(R_Q/N)D$ raises the index by one on $10Q$.

Set $\bar f=\sum_Q\pi_Q(\rho_{c_1R_Q/N}*f)$, where $0<c_1<c_0$ and $\rho\in C_c^\infty(B(0,1))$ has mass one and vanishing moments of orders $1,\ldots,k$.
This operator reproduces polynomials of degree at most $k$.
At $y\in V$, put $r=R(y)/N$.
Bounded overlap gives $r^j|D^j\bar f(y)|\lesssim_j\sup_{B(y,Cr)}|f|$.
For $f=O_k(d;s_i)$ and $X$, subtract the Taylor polynomials at $y$ of degrees $k-1$ and $k$, respectively.
The remainders are $O(d\tau^k)$ and $O(r\tau^k)$, also after applying $(rD)^j$ through orders $k$ and $k+1$, respectively.
Thus for $\bar K=D\bar X$ and small $\delta_0$,
\[
 \bar K^{\pm1},\bar c^{\pm1},\bar H/\delta\in\mathcal S_0(1),\qquad
 \bar K-K_0,\bar c-c,(\bar H-H)/\delta=O_k(\tau^k;N).
\]
Averaging preserves $\operatorname{Tr}\bar H=0$.

Set $\chi=\eta(a/\delta')$ with $\eta$ as in Subsection~\ref{sec:scalar-finite}.
Since $|\eta^{(j)}|\lesssim_{j,\epsilon}\eta^{1-\epsilon}$ for $0<\epsilon<1$, (ii) gives
\begin{equation}\label{eq:sc-cutoff}
 \mathbf1_{a\geq\delta'}\leq\chi\leq\mathbf1_{a>\delta'/2},\qquad
 R^j|D^j(\chi^{\pm1})|\lesssim_{j,\epsilon}\chi^{\pm1-\epsilon}
 \quad(\chi>0).
\end{equation}
On $\{\chi>0\}$ write $\mathcal S_h^{b'}(d)$ for the same estimates as in $\mathcal S_h(d)$ with the extra factor $\chi^{b'-\epsilon}$ for every $\epsilon>0$.
Products add superscripts, scaled derivatives preserve them and $\chi^{\pm1}\in\mathcal S_0^{\pm1}(1)$.
For $b'>0$ all derivatives vanish at the relative boundary in $V$ since $R$ is locally bounded below, so extension by zero gives a smooth member of $\mathcal S_h(d)$.

For $b'>0$, inputs in $\mathcal S_h^{b'}(d)$ satisfy $O(d;N)$ and $\bar K^{\pm1},\bar c^{\pm1}=O(1;N)$.
Thus the single-wave construction applies with $L=N$.
To recover the powers of $\tau$, use $z=(y-y_Q)/R_Q$ on $10Q$.
By \textup{(i)}, $(D_zY_Q)^{\pm1}\in\mathcal S_0(1)$, and
$e=(D_zY_Q)^{-\top}\bar K^\top\nu$,
$N_Q^{-1}\nabla_Y=(D_zY_Q)^{-\top}N_Q^{-1}\nabla_z$ with $N_Q\asymp N$.
Each derivative off the oscillation therefore raises the index by one up to the cutoff $k$.
For cosine inputs this gives $E_c\in\mathcal S_{h+2}^{b'}(d)$ and $E_s\in\mathcal S_{h+1}^{b'}(d)$.
After $k$ passes the residual amplitudes in $\mathcal L$ lie in $\mathcal S_{h+k}^{b'}(d)$ for either sine or cosine inputs.
The original charts preserve both current identities.

\medskip
\noindent\textit{Step 2. The zero mode.}
For the simplex directions of Subsection~\ref{sec:scalar-finite} put
\[
 b_\nu=\ell_\nu(b_*\delta I-\bar H),\qquad
 t_{\nu l}=\chi(2b_\nu)^{1/2}\psi_l,\qquad
 \vartheta_{\nu l}=2^l\nu\cdot\bar X .
\]
Since $\ell_\nu(I)>0$ and $\|\bar H\|_\infty\lesssim\delta$, a fixed large $b_*$ gives $b_\nu\asymp\delta$.
Hence $(b_\nu/\delta)^{\pm1}\in\mathcal S_0(1)$ and $t_{\nu l}\in\mathcal S_0^1(\sqrt\delta)$.
For $z_{\nu l}$ in the same class and bands, sum the waves~\eqref{eq:sc-wave} with principal pairs
$z_{\nu l}(P_\nu,2(I-P_\nu))\cos\vartheta_{\nu l}$.
Write
\begin{align*}
 \mathcal L(F,P)&=2\sum_{\nu,l}z_{\nu l}\cos\vartheta_{\nu l}\,I
                   +O_k(\sqrt\delta\,\tau^k;N),\\
 Q&=FF^\top+FP+PF^\top,\qquad
 Q_*(z)=[Q]_0,\qquad Q_0(z)=\tfrac12\sum_{\nu,l}z_{\nu l}^2P_\nu .
\end{align*}
Only matching cosine or sine pairs contribute to $Q_*$, since the frequencies are distinct up to sign.
The principal pairs give $Q_0$ by $P_\nu(I-P_\nu)=0$.
Each cosine error gains two indices, as does each pair of sine errors.
Thus the bilinear form associated with $Q_*-Q_0$ maps $\mathcal S_{h_1}^1(d_1)\times\mathcal S_{h_2}^1(d_2)$ into $\mathcal S_{h_1+h_2+2}^2(d_1d_2)$.

Starting with $z^{(0)}=t$, set on $\{\chi>0\}$ for $j=0,1$
\[
 E_j=Q_*(z^{(j)})-Q_0(t),\quad
 \Delta z_{\nu l}^{(j)}=-\frac{t_{\nu l}}{2\chi^2 b_\nu}\ell_\nu(E_j),
 \quad z^{(j+1)}=z^{(j)}+\Delta z^{(j)} .
\]
Since $\sum_l t_{\nu l}^2=2\chi^2b_\nu$, we have $Q_0(t)=\chi^2(b_*\delta I-\bar H)$ and $DQ_0(t)\Delta z^{(j)}=-E_j$.
Initially $E_0\in\mathcal S_2^2(\delta)$.
If $E_j\in\mathcal S_{2j+2}^2(\delta)$, the multiplier in the update belongs to $\mathcal S_0^{-1}(\delta^{-1/2})$, so $\Delta z=\Delta z^{(j)}\in\mathcal S_{2j+2}^1(\sqrt\delta)$ and extends smoothly by zero.
Expanding gives
\[
 E_{j+1}=DQ_0(z^{(j)}-t)\Delta z+
 D(Q_*-Q_0)(z^{(j)})\Delta z+Q_*(\Delta z)
 \in\mathcal S_{2j+4}^2(\delta).
\]
Indeed, $z^{(j)}-t\in\mathcal S_2^1(\sqrt\delta)$, the second term gains two indices by the bilinear estimate, and $4j+4\geq2j+4$.
Hence $z=z^{(J)}$ gives $Q_*(z)=Q_0(t)+O_k(\delta\tau^6;N)$.

\medskip
\noindent\textit{Step 3. Nonzero modes and the new error.}
Apply~\eqref{eq:sc-wave} with the same $\bar X,\bar c$ to the negatives of the nonzero modes of $Q$, symmetrizing their coefficients.
By the band construction their frequencies have length comparable to $N/R$ and their amplitudes lie in $\mathcal S_0^2(\delta)$.
This cancels $Q-[Q]_0$ up to $O_k(\delta\tau^k;N)$ in the linear term.
Products with the first waves are $O_k(\delta^{3/2};N)$.
By locality and bounded overlap, the combined increments satisfy
\begin{equation}\label{eq:sc-update}
 \operatorname{supp}_V(Z,T)\subset\{a\geq\delta'/2\},\qquad
 |Z|\lesssim R\sqrt\delta/N,\qquad DZ,T=O_k(\sqrt\delta;N).
\end{equation}

For these increments keep the phases fixed and use $K_0,c$ in place of $\bar K,\bar c$ in $F,P$.
This change and the replacement of $\bar H$ by $H$ cost $O_k(\sqrt\delta\,\tau^k;N)$ by Step~1.
Write $\operatorname{tf}G=G-\operatorname{Tr}(G)I/n$.
With $D=(I+F)(I+H+P)(I+F)^\top$ we have $C_{\mathrm{new}}=cD/\det(I+F)$.
The linear term from the first waves is scalar up to its residual, and $\operatorname{tf}Q_0(t)=-\chi^2\bar H$.
Terms involving $FH$ and cubic terms are $O_k(\delta^{3/2};N)$.
Since $\delta^{3/2}+\sqrt\delta\,\tau^{16}+\delta\tau^6\lesssim\delta'\tau$ by~\eqref{eq:sc-balance},
\begin{align*}
 \operatorname{tf}D
 &=(1-\chi^2)H+O_k(\delta'\tau;N),\\
 H_{\mathrm{new}}&=\frac{n}{\operatorname{Tr}D}\operatorname{tf}D,\qquad
 \frac{n}{\operatorname{Tr}D}=1+O_k(\sqrt\delta;N).
\end{align*}
Choose $\delta_0^{q-1}<1/2$.
All earlier increments are supported in $\{a\geq\delta/2\}$, whereas $1-\chi^2$ is supported in $\{a\leq\delta'\}\subset\{a<\delta/2\}$.
Hence $(1-\chi^2)H=(1-\chi^2)H_A=O_k(\delta';1)$ by (ii) and~\eqref{eq:sc-cutoff}.

\medskip
\noindent\textit{Step 4. Closing the induction.}
Allow twice the bounds of Subsection~\ref{sec:scalar-finite} for $K_0^{\pm1},B^{\pm1}$ and bound the positive-order scaled derivatives of $K_0,B$ through order $k$ by one.
For $H/\delta$ choose a bound larger than its initial supremum bound and twice the cutoff bound above.
Fix $b_*$ accordingly.
The one-step constants are now independent of $i,N_*$ and small $\delta_0$.

At scale $N$ each old derivative of order $j\geq1$ gains $\tau^j$.
Together with~\eqref{eq:sc-update} and the bound on $H_{\mathrm{new}}$, this propagates~\eqref{eq:sc-ind} for small $\delta_0$.
The total relative change of $K_0,B$ is $O(\sum_i\sqrt{\delta_i})=O(\sqrt{\delta_0})$, preserving the inverse bounds.
Fix such a $\delta_0$, perform the finite reduction, then choose $N_*$ large enough for the initial derivative bounds at scale $s_0$.

\subsection{Passage to the limit}\label{sec:scalar-limit}

\begin{proof}[Completion of the proof of Proposition~\ref{prop:scalar}]
Extend each $Z$ continuously by zero off $V$, using $|Z|\lesssim R$.
If $X$ is bi-Lipschitz and fixes $V^c$, integration along the portions of a segment in $V$ gives
$\operatorname{Lip}(Z\circ X^{-1})\leq\kappa=\|DZ(DX)^{-1}\|_\infty$.
Here $\kappa\leq\tau_{\mathrm{red}}<1$ in the finite reduction and $\kappa\leq C\sqrt{\delta_i}<1$ thereafter.
By contraction, $\mathrm{id}+Z\circ X^{-1}$ is onto, with Lipschitz bounds $1+\kappa$ and $(1-\kappa)^{-1}$ for the map and its inverse.
Since $\sum_i\sqrt{\delta_i}<\infty$, the successive maps $X+Z$ are uniformly bi-Lipschitz and fix $V^c$.
By~\eqref{eq:sc-update} they and their inverses converge uniformly to $X$ and $X^{-1}$, and the derivatives and tensors converge uniformly on $V$ to $DX,B_\infty$ with $\inf_V\det DX>0$.

Since $H\to0$, $(b\circ X)I=DX B_\infty DX^\top/\det DX$ defines a uniformly elliptic scalar $b$ almost everywhere in $M$.
Passing to the limit in the pairings preserved by~\eqref{eq:sc-wave} with test function $\psi\circ X$ and changing variables gives~\eqref{eq:sc-pair}.

Fix $y\in V$ and let $i_0=\min\{i:\delta_{i+1}\leq2a(y)\}$.
By~\eqref{eq:sc-update}, all earlier iteration steps leave a neighborhood of $y$ unchanged.
For $j=0,1$, \eqref{eq:sc-balance} gives
\[
 \sum_{i\geq i_0}\sqrt{\delta_i}s_{i+1}^j
 \leq N_*^j\sum_{i\geq i_0}\delta_{i+1}^\lambda
 \lesssim N_*^j a(y)^\lambda .
\]
The series can be differentiated locally since $R$ is bounded below on compact subsets of $V$.
Including the finite reduction supported in $\{a\geq\delta_0/2\}$, we obtain
\[
 \frac{|X(y)-y|}{R}+
 \sum_{j=0}^1R^j\bigl(|D^j(DX-I)|+|D^j(B_\infty-A)|\bigr)
 \lesssim a^\lambda .
\]
Set $f=(b-c_A)\circ X=(b\circ X-c_A)+(c_A-c_A\circ X)$.
For the first difference, smooth dependence on $DX,B_\infty$ and $R|DA|\lesssim1$ give a bound of $Ca^\lambda$ for its value and scaled gradient.
For small $a(y)$, $[y,X(y)]\subset B(y,R(y))$, where $|D^jc_A|\lesssim R(y)^{-j}$ for $j=1,2$ by (ii).
Integration along this segment and the bound on $DX-I$ give the same estimate for the second difference.
Otherwise $y,X(y)$ stay in a compact subset of $M$ since $a$ tends uniformly to zero at $\partial M$ and $X$ fixes $\partial M$.
Thus $|f|+R|\nabla f|\lesssim a^\lambda$.

By condition~\ref{eq:sc-integral}, $f/R,\nabla f\in L^p(V)$.
Since $|\nabla[\eta(R/h)]|\lesssim1/R$, the compactly supported functions $f\eta(R/h)$ converge to $f$ in $W^{1,p}(V)$ by dominated convergence as $h\downarrow0$.
Hence $f\in W^{1,p}_0(V)$.
Zero extension to $M$ and composition with $X^{-1}$ give~\eqref{eq:sc-sob}.
\end{proof}

\section{Proof of Theorem~\ref{thm:below}}\label{sec:assembly}

\begin{proof}
By Proposition~\ref{prop:transfer}, it suffices to verify Condition~\ref{cond:local} for the tree in Proposition~\ref{prop:packing}.
At each split let $M'$ be the parent with its two closed children removed.
On the three faces $\Gamma_i$, $i=0,-,+$, prescribe currents $q_i^j\,\mathrm{d}\mu_i$ for $j=1,2$, where
\[
 q^1=(1,-1,0),\qquad q^2=(1,0,-1).
\]
Choose $J_0$ large enough for Proposition~\ref{prop:collar} on all three faces and for each collar to occupy less than half the available depth.
Identify $\Sigma_i$ with $\Gamma_i$ and apply Proposition~\ref{prop:core} with $m_{\Sigma_i}=m_{\Gamma_i}$, $\kappa_i$ from~\eqref{eq:face-data} and $k_i=k_a=2^{J_0}$.
Fit the cylinders into the remaining space as in Subsection~\ref{sec:exit-waves}.
Apply Proposition~\ref{prop:tail} with the same $\kappa_i$ and, for $n\geq4$, the same $\Lambda_i$.
In the affine coordinates of~\eqref{eq:core-exit}, both potentials and the energy form relative to $\mathrm{d}t\,\mathrm{d}\mu_i$ agree on open entrance bands.
Undoing the affine changes gives two $A$-harmonic potentials $U_1,U_2$ on $M'$ with constant traces and the prescribed currents.
By~\eqref{eq:tail-trace} and interior smoothness, $c_A=\operatorname{Tr}(A)/n$ belongs to $W^{1,p}(M')$ with trace $h_\Gamma$ on each face.

For Proposition~\ref{prop:scalar}, take $a=1$, $R=c\min(1,s)$ in the core and $R=cK^{-1}\omega$ with the weight $a$ of Proposition~\ref{prop:collar} on the collars.
On a fixed overlap inside each entrance band, $K,\mathfrak{B},a\asymp1$ for fixed $J_0$ and $\omega\asymp s$ by~\eqref{eq:core-exit}.
Join the comparable radii and weights there by a smooth cutoff.
By~\eqref{eq:core-sublevel} and~\eqref{eq:tail-budget}, the rank is two almost everywhere and condition~\ref{eq:sc-integral} holds since $\int_0^1 t^{1-p}\,\mathrm{d}t<\infty$.
On the collars, \eqref{eq:tail-shape} and $|D\log K|+|D\log\mathfrak{B}|\lesssim K$ give $\omega+K^{-1}|D\omega|\lesssim1$ almost everywhere.
Thus $|DR|\lesssim c$ since $s$ is Lipschitz.
As $K^{-1}\to0$ at $T$ and $R$ vanishes continuously where the rank drops, its zero extension has Lipschitz constant $O(c)$.
Take it below $1/4$, so $B(y,4R(y))\subset V$ for every $y\in V$.
Write $R_y=R(y)$.
In the core set $F_y=(U_1,U_2)$ and $\ell=1$.
On a collar freeze the denominator at $y$ by setting $F_y(x)=(t(x),v(x)/(K(y)\mathfrak{B}(y)))$ and $\ell=K(y)^{-1}$.
There $|DF_y(y)|\asymp1$ and the exterior product of its rows has norm comparable to $\omega(y)$.
Thus $\sigma_{\min}(DF_y(y))\asymp R_y/(c\ell)$ in both regions.
On $B(y,4R_y)$, interior smoothness and~\eqref{eq:tail-shape} give $|D^jF_y|\lesssim_j\ell^{1-j}$ for $j\geq1$, since $K,\mathfrak{B}$ stay comparable to their central values.
Set $L_y=(DF_y(y)DF_y(y)^\top)^{-1/2}$, so $\|L_y\|\lesssim c\ell/R_y$.
Complete $L_y(F_y(y+R_y z)-F_y(y))/R_y$ by linear coordinates to make the differential at zero orthogonal.
Derivatives of order $j\geq2$ are bounded by $C_jc(R_y/\ell)^{j-2}\lesssim_j c^{j-1}$.
For small $c$ the differential stays within $1/2$ of its value at zero on $|z|<4$, giving a bi-Lipschitz chart.
Differentiating the inverse identity gives the remaining bounds in \textup{(i)}.
Condition \textup{(ii)} follows from~\eqref{eq:tail-shape}, \eqref{eq:tail-physical} and interior smoothness.
Proposition~\ref{prop:scalar} gives a common scalar conductivity $b'\in W^{1,p}(M')$ with trace $h_\Gamma$ on each face.
Both $U_j\circ X^{-1}$ retain their constant traces and prescribed currents.

The conductivities at all splits have matching traces by~\eqref{eq:face-data}, so they define a uniformly elliptic $b\in W^{1,p}(M)$ satisfying~\eqref{eq:trace-local}.
Along the path from the root to a leaf $i$, choose at each split the potential corresponding to the next child.
Add constants to match successive traces and extend by the constant trace on each unused branch.
This gives $V_i\in H^1(M)$ constant on each boundary component.
Since each intermediate face carries the same measure on both sides, summing along the path gives, for every $z\in H^1(M)$,
\[
 \int_M b\nabla V_i\cdot\nabla z\,\mathrm{d}x
 =\sum_{\Gamma\to\Gamma'}\left(\int_\Gamma z\,\mathrm{d}\mu_\Gamma
 -\int_{\Gamma'}z\,\mathrm{d}\mu_{\Gamma'}\right)=m_0 z-m_i z.
\]
Thus Condition~\ref{cond:local} holds for all leaves with the same $b$.
\end{proof}

\appendix

\section{Proof of Proposition~\ref{prop:collar}}\label{app:packets}

Keeping $\widehat A e_1=e_1$, we build $v$ from localized waves of increasing frequency and decreasing amplitude.
A weighted variational argument corrects the potential and angular block.
We then choose one complex coefficient per direction off the entrance axes to obtain~\eqref{eq:tail-budget}.
For fixed meridian, $p$, auxiliary choices and derivative orders, all constants are uniform in the coefficients and sufficiently large $J_0$.

\subsection{Scales and logarithmic weights}\label{sec:scale}
With $\Theta=(X,Z)$, $K=2^\tau$ and $d=T-t=K^{-b}$ as in Section~\ref{sec:core}, put $\zeta=p\lambda=p/5$ and
\[
 \varepsilon=\frac{\zeta b}{5+\zeta},\quad
 w_*=b-\varepsilon,\quad\alpha_*=b+\varepsilon,\quad
 M=\lceil5/b\rceil-1,\quad L=dK^{-\alpha_*},\quad r_*=K^{-1+\alpha_*},\quad P=K/d.
\]
A subscript $j$ on a scale denotes its value at $\tau=j$.
On disks of radius comparable to $r_{*,j}$ spaced at distances comparable to $L_j$, we allow a larger correction controlled by $w_*$.
Outside the disks we correct the phase $M$ times.
We have $0<\varepsilon<b/10$ and
\begin{equation}\label{eq:packet-balance}
 b+4\alpha_*-\zeta w_*=2-p-\varepsilon,\qquad
 (M+2)b\geq5+b>5+\varepsilon .
\end{equation}

For localization at distance $r$ from a disk center, set
\[
 \nu_*=1-b-2\alpha_*,\qquad \upsilon=1-\varepsilon/\nu_*,
 \qquad \mathcal{H}(r)=PL^2(r/L)^\upsilon .
\]
Since $\nu_*-\alpha_*-\varepsilon=1-4\alpha_*>p-1>0$, we have $0<\upsilon<1$.
Also $r_*/L=K^{-\nu_*}$, $\mathcal{H}(r_*)=K^\varepsilon$ and $\mathcal{H}(L)=K^{\nu_*}$.
On $[r_*,L]$, $\mathcal{H}(r)/(Kr)$ decreases from $K^{-b}$ and $Pr^2/\mathcal{H}(r)$ increases to one.
This gives, for $r_*\lesssim r\lesssim L$,
\begin{equation}\label{eq:powers}
 (Kr)^{-1}\lesssim K^{-\alpha_*},\qquad
 Pr^2\lesssim\mathcal{H}(r),\qquad
 \frac{\mathcal{H}(r)}{Kr}\lesssim K^{-b},\qquad
 L/d=K^{-\alpha_*}.
\end{equation}

In $\tau$, interpolate $S$ smoothly from $I$ to $S_{\mathrm g}$ on $J_0+[1,2]$ and $k$ from $k_a$ to $K$ on $J_0+[0,1/8]$, using the respective endpoint formulas outside these intervals.
Define
\[
 \mathcal{F}'=k,\qquad \mathcal{F}(t_a)=0,\qquad
 G=\operatorname{diag}(1,S),\qquad
 \mathscr L=\partial_t^2+\operatorname{div}_\Theta(S\nabla_\Theta).
\]
Since $\partial_t\tau=(bd\log2)^{-1}$ and $S_{\mathrm g}|_{d=0}=I$, we have
\[
 |\partial_t^l\partial_\Theta^\beta(S-I)|\lesssim_{l,\beta}d^{1-l},
 \qquad k\asymp K,\qquad |k^{(l)}|\lesssim_l Kd^{-l}.
\]
We scale derivatives of order $l$ by $k^{-l}$.
All scales are comparable to their central values on balls of radius $O(k^{-1})$ since $kd\to\infty$ uniformly as $J_0\to\infty$.

For $j\geq J_0$ take centers $\Theta_i$ in $l_j\mathbb{Z}^2$ modulo the periods of Subsection~\ref{sec:collar-coordinates}, where $l_j=\pi\,2^{-\lfloor(b+\alpha_*)j\rfloor}\asymp L_j$ divides each period component.
With $z=\Theta-\Theta_i$, $\sigma=(|z|^2+r_{*,j}^2)^{1/2}$ and $H_j=K_j^{\nu_*}$, define the logarithmic amplitude of the peak $(j,i)$ by
\begin{equation}\label{eq:base1}
 g_{ji}=-\mathcal{F}-H_j[D_j(\tau)+C_0(\sigma/L_j)^\upsilon].
\end{equation}
Write $s=\tau-j$ and take $D_j=C_*s^2$ for $j>J_0$.
For $j=J_0$ take $D_j=C_*$ on $s\leq-3/4$, $-C_*/2$ on $[-1/2,-1/4]$ and $C_*s^2$ on $s\geq-1/8$, blending adjacent formulas by smooth cutoffs flat at the endpoints.

The outer cutoffs decrease from one to zero as $|z|/l_j$ and $|s|$ range from $2$ to $3$.
For $j>J_0$ multiply by a cutoff rising from zero to one on $J_0+[0,1/8]$ in $\tau$.
For $j=J_0$ replace the left time transition by a rise on $J_0+[-3/2,-1]$.
The entrance cutoff $\chi_{\mathrm{in}}$ falls from one to zero on $J_0+[-1/2,-1/4]$.

Call a peak active where its outer cutoffs are positive.
Let $\log\mathfrak{B}$ be the maximum of the uncut $g_{ji}$ over active peaks, including $-\mathcal{F}$ wherever $\chi_{\mathrm{in}}>0$.
There are $O(1)$ candidates at each point.
Choose $C_0$ for the curvature bound below and then $C_*\gg C_0$.
Each branch lies at least $cK^{\nu_*}$ below the maximum wherever its cutoff varies.
Indeed, the nearest center is within $l_j/\sqrt2$, whereas the spatial transition starts at $2l_j$.
For the time transitions measure $H_jD_j$ in units of $C_*K^{\nu_*}$.
On the quadratic branches with $2\leq|s|\leq3$, log concavity gives $2^{-\nu_*s}s^2\geq1$, compared with at most $\sqrt2/4$ at a nearest integer.
On $J_0+[0,1/8]$ the new groups contribute at least $(7/8)^2$ and the first at most $1/64$.
The entrance dominates as the first group turns on, and the plateau $D_{J_0}=-C_*/2$ reverses the comparison as the entrance waves turn off.
Until $s=-1/8$ only the first group then remains active.

Thus branches within $O(1)$ of the maximum have outer cutoffs equal to one.
On slightly enlarged supports we have, for $l\geq1$,
\begin{equation}\label{eq:base2}
 |\partial_t^l(g_{ji}+\mathcal{F})|\lesssim_l H_jd^{-l},\qquad
 |\partial_\Theta^l g_{ji}|\lesssim_l H_j(\sigma/L_j)^\upsilon\sigma^{-l}.
\end{equation}
Mixed derivatives vanish.
By the gap and~\eqref{eq:base2}, $\log\mathfrak{B}$ is locally Lipschitz with
\begin{equation}\label{eq:loglip}
 |\partial_t(\log\mathfrak{B}+\mathcal{F})|\lesssim K^{1-2\alpha_*},\qquad
 |\nabla_\Theta\log\mathfrak{B}|\lesssim K^{1-b}\quad\text{a.e.}
\end{equation}
For $\tau\geq J_0-2$, integrating $k\asymp K$ from $t_a$ gives $\mathcal{F}\asymp Kd\gg K^{\nu_*}$, hence $\mathfrak{B}=O_N(K^{-N})$ for every $N$.

\subsection{Localized waves}

\medskip
\noindent\textit{Step 1. Curvature of the logarithmic amplitude.}
At each point outside the central disks we need waves in two distinct angular directions.
Suppose $|\tau-j|\leq4$, $\tau\geq J_0-2$ and $D_{\mathrm c}r_{*,j}\leq r=|z|\leq4l_j$, so $K\asymp K_j$ and $d\asymp d_j$.
For each angular unit vector $e$,
\begin{equation}\label{eq:curv}
 \partial_{ee} g_{ji}=
 C_0\upsilon H_jL_j^{-\upsilon}\sigma^{\upsilon-2}
       \left((2-\upsilon)\frac{(e\cdot z)^2}{\sigma^2}-1\right).
\end{equation}
For large $D_{\mathrm c}$ and $e$ in a fixed narrow cone about $\pm z/r$, the parenthesis is at least $(1-\upsilon)/2$.
Thus $\partial_{ee}g_{ji}\gtrsim C_0\mathcal{H}(r)/r^2$, while $\partial_{tt}g_{ji}\geq-CP-O(C_*H_j/d^2)$.
Since $Pr^2\lesssim\mathcal{H}(r)$ and $H_j/d^2=O(PK^{-2\alpha_*})$, choosing $C_0$, then $C_*$ and finally $J_0$ sufficiently large gives
\begin{equation}\label{eq:positive}
        \partial_{tt}g_{ji}+\partial_{ee}g_{ji}
                   \geq c\mathcal{H}(r)/r^2 .
\end{equation}
The bound persists with $e$ replaced by $Se/(e^\top Se)^{1/2}=e+O(d)$, freezing $S$ at the point of evaluation.

\medskip
\noindent\textit{Step 2. Construction of the phase.}
Fix a center $y_c=(t_c,\Theta_c)$ in this region and an admissible direction $e$.
Freeze $r=|\Theta_c-\Theta_i|$ and set
\[
 g=g_{ji},\qquad (u,x)=(t-t_c,\Theta-\Theta_c)/r,\qquad
 H_c=\mathcal{H}(r)|_{t_c},\qquad \Lambda=k(t_c)r .
\]
Since $r\lesssim L\ll d$ and $t_c-t_a\geq(2^b-1)d$ at the center, a fixed small ball in $(u,x)$ stays in the collar.
The variation of $\tau$ there is $O(r/d)$.
With $i$ time derivatives and $n$ angular derivatives, $i+n\geq1$, the rescaled bound on $S$ is $O(r^{i+n}d^{1-i})=O(r)$.
Thus $G-G(y_c)$ and the first-order coefficients of $\Delta'=r^2\mathscr L$ are $O_l(r)$ in $C^l$.
With $S_c=S(y_c)$ put
\[
 \pi_c=\frac{e}{(e^{\top} S_c e)^{1/2}},\quad w=S_c\pi_c,\quad
 \Phi_0=-u+\mathrm{i}\pi_c\cdot x,\quad
 \mathcal{C}=-\partial_u+\mathrm{i} w\cdot\nabla_x .
\]
Since $v_0=\nabla\Phi_0$ satisfies $v_0^\top G(y_c)v_0=0$, we seek a phase of the form
\begin{equation}\label{eq:ph}
 \Psi_c=g(y_c)+\Lambda\Phi_0+H_c f,\qquad B=(g-g(y_c)+\Lambda u)/H_c .
\end{equation}
The term $\Lambda u$ cancels the linear contribution of $-\mathcal{F}$.
By~\eqref{eq:base2}, $H_jr/(dH_c)\lesssim(L/d)(r/L)^{1-\upsilon}$ and $Pr^2\lesssim H_c$ give uniform $C^l$ bounds for $B$.
By~\eqref{eq:positive}, $\kappa_c=(B_{uu}+\partial_w^2B)(0)/(1+|w|^2)\geq c>0$.
For localization choose a quadratic polynomial $f^0$ with
\begin{equation}\label{eq:tangent}
 \mathcal{C} f^0=0,\qquad
 \Re f^0=\operatorname{Tay}_{0,2}B-\tfrac12\kappa_c(u^2+|x|^2).
\end{equation}
Indeed, with $\xi_c=w\cdot x/|w|^2$ and the transverse coordinate fixed, the prescribed real part is harmonic in $(u,\xi_c)$.
Its harmonic conjugate for $u-\mathrm{i}\xi_c$ gives $f^0$ with uniformly bounded coefficients.

\medskip
\noindent\textit{Step 3. Reduction of the residual.}
Define the residual $\mathcal{R}(f)$ by
\[
 \frac{\mathrm{e}^{-\Psi_c}\Delta'\mathrm{e}^{\Psi_c}}{2\Lambda H_c}
 =\frac{\Delta'\Psi_c+\nabla\Psi_c^\top G\nabla\Psi_c}{2\Lambda H_c}
 =\mathcal{C}f+\mathcal{R}(f).
\]
On bounded subsets of $C^{l+2}$,
\[
 \|\mathcal{R}(f)\|_{C^l}\lesssim_l K^{-b},\qquad
 \|\mathcal{R}(f)-\mathcal{R}(\tilde f)\|_{C^l}
 \lesssim_l K^{-b}\|f-\tilde f\|_{C^{l+2}} .
\]
Indeed, $v_0^\top G(y_c)v_0=0$, $G-G(y_c)=O_l(r)$ and $\Delta'\Phi_0=O_l(r)$.
Thus the terms independent of $f$ are $O_l(\Lambda r/H_c)=O_l(d)$ since $Pr^2\lesssim H_c$.
After subtracting the frozen cross term $\mathcal C f$, the linear and quadratic terms are $O_l(r+\Lambda^{-1}+H_c/\Lambda)=O_l(K^{-b})$ by~\eqref{eq:powers}.

On concentric boxes $Q'\Subset Q$ about zero, apply the Cauchy--Green formula in $(u,\xi_c)$ to the source cut off in $Q$ and unchanged on $Q'$.
Subtracting an affine function in $\ker\mathcal C$ gives a real-linear right inverse with
\[
 \|R_{Q',Q}g_0\|_{C^l(Q')}\leq C_l\|g_0\|_{C^{l+1}(Q)},\qquad
 j^1_0\Re R_{Q',Q}g_0=0 .
\]
The real parts of $1$, $u-\mathrm{i}\xi_c$, $\mathrm{i}(u-\mathrm{i}\xi_c)$ and the transverse coordinate span the real affine functions.
Differentiating the source and removing the real affine part gives the bound uniformly since $|w|\asymp1$.

On $M+1$ nested boxes with fixed positive gaps use the corresponding right inverses $R_i$ to define
\[
 E_i=\mathcal{C} f^i+\mathcal{R}(f^i),\qquad f^{i+1}=f^i-R_i E_i,\qquad
 E_{i+1}=\mathcal{R}(f^{i+1})-\mathcal{R}(f^i)\quad(i<M).
\]
Starting with $E_0=O_l(K^{-b})$, we have $\|E_{i+1}\|_{C^l}\lesssim_l K^{-b}\|E_i\|_{C^{l+3}}$.
Only finitely many derivatives are needed at each order since $M$ depends only on $p$.
It follows that $f^M-f^0=O_l(K^{-b})$ and $E_M=O_l(K^{-(M+1)b})$.
For $f=f^M$, $\Re f-B$ has zero first jet and Hessian $-\kappa_c I+O_M(K^{-b})$ at zero.
Taylor's formula gives, for $h=(u,x)$ and a small fixed $\rho_0$,
\begin{equation}\label{eq:gap}
       -C_2 H_c |h|^2\leq \Re\Psi_c-g(t,\Theta)
                         \leq-c_2 H_c |h|^2,\qquad |h|\leq2\rho_0 .
\end{equation}
Multiplying $\mathrm{e}^{\Psi_c}$ by a smooth cutoff falling from one to zero on $\rho_0\leq|h|\leq2\rho_0$ gives a wave $V_c$ satisfying
\begin{equation}\label{eq:one-packet}
 k^{-l}|\partial^l V_c|+k^{3+\varepsilon-l}|\partial^l\mathscr L V_c|
 \lesssim_l \exp(g-c_5H_c|h|^2).
\end{equation}
Indeed, $r^{-2}\Lambda H_c\lesssim k^2K^{-b}$, so $r^{-2}\Lambda H_c E_M=O_l(k^{-3-b})$ by~\eqref{eq:packet-balance}.
Each scaled derivative costs a factor $(kr)^{-1}\asymp\Lambda^{-1}$ against phase derivatives of size $O_l(\Lambda)$.
On the cutoff transition, $H_c\gtrsim K^\varepsilon$.
Thus the exponential gap in~\eqref{eq:gap} absorbs every fixed power of $K$ for $0<c_5<c_2$.

\medskip
\noindent\textit{Step 4. Placement and separation of the waves.}
Divide $[2D_{\mathrm c}r_{*,j},3l_j]$ into dyadic annuli, truncating the last if necessary.
On the product of each annulus $A$ of inner radius $r_A$ with the closed time support of the peak, take a maximal $h_A$-separated set of centers, where $h_A=r_A/\sqrt{\mathcal H_j(r_A)}$.
At every point a nearest center lies within $h_A$, so $|h|\lesssim H_c^{-1/2}$ and $|V_c|\geq c_1\mathrm{e}^{g_{ji}}$ by~\eqref{eq:gap}.
For $2\rho_0<1/3$ the radial supports lie in $[r_A/2,3r_A]$.
These intervals have bounded overlap, and each shell $[m,m+1)h_A$ contains $O((1+m)^3)$ centers.
Thus~\eqref{eq:one-packet} is summable uniformly over the centers.

To prevent cancellation among waves sharing a coefficient, give each center a color with three entries.
The first separates peaks with intersecting closed outer supports, the second is the annulus index modulo three, and the third separates centers of the same net within $R_0h_A$.
At any time only a bounded number of levels $j$ overlap, with comparable spatial spacings.
The packing bound thus permits a greedy coloring with a number of colors depending on $R_0$ but independent of $J_0$.
Annuli with the same second entry have disjoint enlarged radial supports within a given peak.
At a point where the peak cutoffs equal one, other contributing centers of the nearest center's color lie in the same net at distance at least $(R_0-1)h_A$.
In any one direction their total absolute contribution is bounded by
$C\mathrm{e}^{g_{ji}}\sum_{m\geq R_0-2}(1+m)^3\mathrm{e}^{-cm^2}$.
Fix $R_0$ so this is less than $\tfrac12 c_1\mathrm{e}^{g_{ji}}$.

For each color choose finitely many lines dense enough in the projective line to supply two distinct lines in every admissible cone.
For the disks reserve two further lines for each value of the first color entry.
Reserve the coordinate axes for the entrance.
Choose all these sets pairwise disjoint and independent of $J_0$.
Take one unit vector on each line, using the positive coordinate directions on the axes.
Denote the resulting finite set by $\mathcal{E}$ and use two admissible directions at each center.

\subsection{The incident field}\label{sec:incident}

For each peak multiply the sum of its packets by a cutoff rising from zero to one on $2\leq |z|/(D_{\mathrm c}r_{*,j})\leq3$.
Add the two disk waves
\[
 \chi_{\mathrm c}(z/r_{*,j})\sum_e
 \exp\{g_{ji}+\mathrm{i}k(t)\pi_{i,e}(t)\cdot z\},\qquad
 \pi_{i,e}(t)=\frac{e}{(e^\top S(t,\Theta_i)e)^{1/2}},
\]
where $e$ runs over the assigned disk directions and $\chi_{\mathrm c}$ falls from one to zero on $3\leq |z|/(D_{\mathrm c}r_{*,j})\leq4$.
Apply the outer cutoffs to both sums and include the entrance waves
$\chi_{\mathrm{in}}\mathrm{e}^{-\mathcal{F}}(\mathrm{e}^{\mathrm{i} k_a X}+\mathrm{e}^{\mathrm{i} k_a Z})$.

Let $C_e$ be the sum of the waves in direction $e\in\mathcal{E}$ over all scales, including their cutoffs.
Assign one coefficient $\beta_e$ to this sum.
Set $\beta_e=1$ on the entrance axes and choose all other real and imaginary parts independently and uniformly on $[1,2]$.
Define
\[
 v^0=\Re\sum_e\beta_e C_e,\qquad D=\Big(\sum_e|C_e|^2\Big)^{1/2}.
\]
The amplitude $D$ is independent of the coefficients.
For $\tau\leq J_0-2$ only the exact entrance waves occur.
Continue them to $t<t_a$ with $(S,k,\mathfrak{B})=(I,k_a,\mathrm{e}^{-\mathcal{F}})$ to avoid imposing boundary conditions at $t_a$.

Let $E$ be the union of the disks $|z|\leq4D_{\mathrm c}r_{*,j}$ over the time supports of their peaks.
For every direction $e$ and $l\geq0$,
\begin{equation}\label{eq:raw}
 k^{-l}|\partial^l C_e|\lesssim_l\mathfrak{B},\qquad
 k^{-2-l}|\partial^l\mathscr L C_e|\lesssim_l\mathfrak{B}
 \begin{cases}k^{-b}&\text{on }E,\\
 k^{-5-\varepsilon}&\text{off }E.\end{cases}
\end{equation}
For the packets this follows by Gaussian summation of~\eqref{eq:one-packet}.
By linearity the bounds extend to $v^0$ and its derivatives in the coefficient parameters.
Scaled derivatives of the inner cutoffs cost $(kr_*)^{-1}\lesssim K^{-\alpha_*}$ on $E$.
The gap in Subsection~\ref{sec:scale} absorbs derivatives of all outer cutoffs, including $\chi_{\mathrm{in}}$.

For the disk phase $\Psi=g_{ji}+\mathrm{i}k\pi_{i,e}\cdot z$, we have $\partial_t^l(\pi_{i,e}-e)=O_l(d^{1-l})$ and $k^{-1}\partial_t\Im\Psi=O(r_*/d)$.
By~\eqref{eq:base2}, $H_j/(kd)\lesssim K^{-2\alpha_*}$ and $\mathcal H_j(r_{*,j})/(kr_{*,j})\lesssim K^{-b}$.
Further scaled derivatives contribute factors $(kd)^{-1}$ or $(kr_*)^{-1}$, both $O(K^{-\alpha_*})$.
Thus, also under scaled differentiation,
\[
 k^{-1}\nabla\Psi=(-1,\mathrm{i}\pi_{i,e})+O(K^{-b}),\qquad
 k^{-2}\mathrm{e}^{-\Psi}\mathscr L\mathrm{e}^{\Psi}=
 \pi_{i,e}^\top(S(t,\Theta_i)-S(t,\Theta))\pi_{i,e}+O(K^{-b}).
\]
The matrix difference is $O(dr_*)$ by the angular bounds on $S$ and $k^{-1}\lesssim r_*$.
Since $b+3\alpha_*<1$, $dr_*+r_*/d=o(K^{-b})$, proving~\eqref{eq:raw}.

On a ball of radius $O(k_0^{-1})$ about $(t_0,\Theta_0)$, write $k_0=k(t_0)$ and remove the common decay and principal oscillation by setting
$B_e=\mathrm{e}^{\mathcal{F}-\mathrm{i} k(t)e\cdot(\Theta-\Theta_0)}C_e$.
Then for $l\geq1$,
\begin{equation}\label{eq:slow}
 k^{-l}|\partial^l B_e|\lesssim_l k^{-b} \mathrm{e}^{\mathcal{F}}\mathfrak{B} .
\end{equation}
Indeed, $|\pi_c-e|\lesssim d$ and $|k-k(t_c)|\lesssim kr/d$ on each packet.
By~\eqref{eq:ph}, the first scaled derivative of the remaining phase is $O(d+r/d+H_c/(kr)+(kd)^{-1})$ and higher ones are $O_l(H_c/(kr)^l+(kd)^{-1})$.
The packet cutoffs cost $O((kr)^{-1})$ per scaled derivative.
The disk bounds above and Gaussian summation give~\eqref{eq:slow}.

\begin{lemma}\label{lem:lower}
Throughout the extended cylinder,
\begin{equation}\label{eq:lower}
 D\asymp\mathfrak{B} .
\end{equation}
For fixed $c_0>0$ and sufficiently large $J_0$, wherever an active peak satisfies $\mathrm{e}^{g_{ji}}\geq c_0\mathfrak{B}$, two distinct directions other than the entrance axes satisfy $|C_e|\gtrsim c_0\mathfrak{B}$.
\end{lemma}
\begin{proof}
The upper bound follows from~\eqref{eq:raw} since $\mathcal{E}$ is finite.
For large $J_0$ the gap in Subsection~\ref{sec:scale} forces the outer cutoffs of any such peak to equal one.
If $|z|\leq3D_{\mathrm c}r_{*,j}$, both disk waves have cutoff one and no other wave contributes in either direction.
Otherwise the inner packet cutoff equals one.
In each direction of a nearest center, only packets of its color contribute.
The nearest packet has modulus at least $c_1\mathrm{e}^{g_{ji}}$, so the Gaussian tail bound gives $|C_e|\geq(c_1/2)\mathrm{e}^{g_{ji}}$.
In both cases the choice of directions is independent of the coefficients.
A maximizing peak thus gives the lower bound for $D$.
If the entrance attains the maximum, both entrance waves have modulus $\mathfrak{B}$.
\end{proof}

Since $\mathrm{e}^{\mathcal{F}}D$ is the norm of $(B_e)_e$,~\eqref{eq:lower} and~\eqref{eq:slow} give
$k^{-l}|\partial^l\log(\mathrm{e}^{\mathcal{F}}D)|\lesssim_l k^{-b}$ for $l\geq1$.
In rescaled coordinates $(s,y)=k_0(t-t_0,\Theta-\Theta_0)$, we have $k/k_0=1+o(1)$ and $D/D_0=\mathrm{e}^{-s}(1+o(1))$, where $D_0=D(t_0,\Theta_0)$.
By~\eqref{eq:slow}, the variation of $B_e$ is $o(\mathrm{e}^{\mathcal{F}(t_0)}D_0)$ on each fixed rescaled ball.
Freezing $B_e$ at the center gives, uniformly in every $C^l$ norm on fixed balls as $J_0\to\infty$,
\begin{equation}\label{eq:frozen}
 \frac{v^0}{D_0}=\mathrm{e}^{-s}\Re\sum_e c_e\mathrm{e}^{\mathrm{i}e\cdot y}+o(1),
 \qquad c_e=\frac{\beta_e C_e(t_0,\Theta_0)}{D_0},\qquad
 1\leq\sum_e|c_e|^2\leq8 .
\end{equation}

\subsection{The weighted variational problem}\label{sec:weighted}

Fix the coefficients and work over $\mathbb{R}$ on $\mathcal C_T=(-\infty,T)\times\mathbb{T}^2$ with measure $\mathrm{d}t\,\mathrm{d}\vartheta$.
We seek corrections of size $aD$ to the potential and $a$ to the angular matrix.
By~\eqref{eq:raw} we can take $a=k^{-5}$ away from the disks and increase it on $E$.

For each disk choose a smooth cutoff $0\leq\chi_{ji}\leq1$ equal to one on the disk throughout the time support of the peak.
Support it in the doubled disk and enlarge the time interval by $1/4$ in $\tau$ at each end.
Put $\chi=1-\prod(1-\chi_{ji})$ and $E^+=\operatorname{supp}\chi$.
Since $r_*/L=o(1)$, the enlarged disks have bounded overlap.
On $I_j$ there are $O(L_j^{-2})$ disks of duration $O(d_j)$, so
\begin{equation}\label{eq:area}
 |E^+\cap I_j|\lesssim d_j r_{*,j}^2 L_j^{-2}=K_j^{-2+b+4\alpha_*},
 \qquad k^{-l}|\partial^l\chi|\lesssim_l k^{-\alpha_* l}.
\end{equation}
Here $I_j$ includes the angular torus.
Set $a=k^{-5(1-\chi)-w_*\chi}$ and $\mathfrak{m}=aD$.
Thus $k^{-5}\leq a\leq k^{-w_*}$, with equality on the left off $E^+$ and on the right on $E$.
For $l\geq1$,~\eqref{eq:area} and $1-b>\alpha_*$ give
$k^{-l}|\partial^l\log a|\lesssim_l k^{-\alpha_*l}(1+\log k)=o(1)$.
Thus~\eqref{eq:lower},~\eqref{eq:slow} and~\eqref{eq:raw} yield
\begin{equation}\label{eq:weight-decay}
 \partial_t\log\mathfrak{m}=-k+o(k),\qquad
 |\partial^l\mathfrak{m}|\lesssim_l k^l\mathfrak{m},\qquad
 k^{-l}\left|\partial^l\frac{\mathscr L v^0}{k^2\mathfrak{m}}\right|
 \lesssim_l k^{-\varepsilon}.
\end{equation}
Indeed, division by $a$ costs $k^{w_*}$ on $E$ and at most $k^5$ elsewhere, with $w_*-b=-\varepsilon$.
Since~\eqref{eq:raw} holds separately in each direction, the last estimate also holds after differentiation in any real coefficient parameter.

For the adjoint of the angular correction put
$C_\phi=\operatorname{sym}(\nabla_\Theta v^0\otimes\nabla_\Theta\phi)$, where $\operatorname{sym}B=(B+B^\top)/2$.
The following estimate allows $\nabla_\Theta v^0$ to vanish.

\begin{lemma}\label{lem:coercive}
For every real $\phi\in C_c^\infty(\mathcal C_T)$,
\begin{equation}\label{eq:coercive}
 \sum_{l=0}^2\|\mathfrak{m} k^{2-l}\partial^l\phi\|_2
 \lesssim \|\mathfrak{m}\mathscr L\phi\|_2+\|a C_\phi\|_2 .
\end{equation}
\end{lemma}

\begin{proof}
Put $P^0=\nabla_\Theta v^0/(kD)$.
For every $\delta>0$ and all sufficiently large $J_0$, on each unit ball in the variables of~\eqref{eq:frozen} we have
\[
 \|g\|_2^2\leq C_\delta\|\operatorname{sym}(P^0\otimes g)\|_2^2
        +\delta\|\nabla_{s,y}g\|_2^2,\qquad g\in H^1(B_1;\mathbb{R}^2).
\]
Otherwise there would be a sequence with $J_0\to\infty$, $\|g\|_2=1$, bounded $H^1$ norm and $\operatorname{sym}(P^0\otimes g)\to0$ in $L^2$.
By Rellich compactness and~\eqref{eq:frozen}, a subsequence gives a strong $L^2$ limit $g$ of unit norm and a uniform limit
$P_\infty=\nabla_y\Re\sum_{e\in\mathcal{E}} c_e\mathrm{e}^{\mathrm{i}e\cdot y}$ of $P^0$.
Since $\mathcal{E}$ contains one vector per line, the frequencies $\pm e$ are distinct.
The bound $\sum_e|c_e|^2\geq1$ makes the analytic sum nonconstant.
Hence $P_\infty\neq0$ almost everywhere.
Passing to the limit gives $\operatorname{sym}(P_\infty\otimes g)=0$.
Since $2|\operatorname{sym}(P_\infty\otimes g)|^2\geq|P_\infty|^2|g|^2$, this contradicts $\|g\|_2=1$.

Since $\operatorname{Lip}(1/k)=o(1)$ and $\inf k(T-t)\to\infty$, the fivefold enlargements of a maximal disjoint family of balls of radius $1/(5k)$ cover the cylinder with bounded overlap.
On each enlarged ball $k,\mathfrak{m}$ are comparable to their central values by~\eqref{eq:weight-decay}.
Apply the local estimate to $u=\nabla_\Theta\phi$ and sum with weights $(\mathfrak{m}_0 k_0)^2$ to get
\[
 \|\mathfrak{m} k u\|_2^2\leq C_\delta\|aC_\phi\|_2^2+
 C\delta\|\mathfrak{m}\partial u\|_2^2 .
\]
Here $\mathfrak{m} k\operatorname{sym}(P^0\otimes u)=aC_\phi$.
Testing $\mathscr L u_i=\partial_{\Theta_i}\mathscr L\phi-\operatorname{div}_\Theta((\partial_{\Theta_i}S)u)$ against $\mathfrak{m}^2u_i$ and using ellipticity and $|\partial\log\mathfrak{m}|+|\partial S|\lesssim k$ gives
$\|\mathfrak{m}\partial u\|_2\lesssim\|\mathfrak{m}\mathscr L\phi\|_2+\|\mathfrak{m} k u\|_2$.
Substituting this bound into the preceding display and choosing $\delta$ small controls both $\mathfrak{m}\partial u$ and $\mathfrak{m} k u$ by the right side of~\eqref{eq:coercive}.
The identity $\phi_{tt}=\mathscr L\phi-\operatorname{div}_\Theta(Su)$ gives the remaining second derivative.

Finally, $-\partial_t(k\mathfrak{m}^2)\gtrsim k^2\mathfrak{m}^2$ by~\eqref{eq:weight-decay} and $|k'|/k^2=o(1)$.
Integration against $f^2$ for real $f\in C_c^\infty$ gives $\|k\mathfrak{m} f\|_2\lesssim\|\mathfrak{m} f_t\|_2$.
Apply this to $\phi_t$ and then $k\phi$, absorbing the term with $k'$.
\end{proof}

\subsection{The linear inverse and the exact equations}

For $U=k^2\mathfrak{m}\phi$ define
\[
 \mathscr P U=\mathfrak{m}\mathscr L\phi,\qquad
 \mathscr Q U=aC_\phi,\qquad
 \mathscr N=\mathscr P^*\mathscr P+\mathscr Q^*\mathscr Q ,
\]
where the adjoints are taken in unweighted $L^2$.
By~\eqref{eq:raw},~\eqref{eq:lower} and~\eqref{eq:weight-decay}, the coefficients of $\mathscr P,\mathscr Q$ have uniform bounds of every order in the rescaled coordinates.
The product rule and Lemma~\ref{lem:coercive} give on $C_c^\infty$
\begin{equation}\label{eq:collar-space}
 \|U\|_{\mathbb{H}}^2:=\sum_{l=0}^2\|k^{-l}\partial^l U\|_2^2
 \asymp\sum_{l=0}^2\|\mathfrak{m} k^{2-l}\partial^l\phi\|_2^2
 \asymp\|\mathscr P U\|_2^2+\|\mathscr Q U\|_2^2 .
\end{equation}
Complete $C_c^\infty$ in the first norm to obtain a space $\mathbb{H}$ independent of the wave coefficients.
With $Z=(\mathscr P,\mathscr Q)$, the Riesz representation theorem gives for each $f\in L^2$ a unique $U=\mathscr N^{-1}f\in\mathbb{H}$ satisfying
$(ZU,ZV)_2=(f,V)_2$ for all $V\in\mathbb{H}$, with $\|U\|_{\mathbb{H}}\lesssim\|f\|_2$.
Set $w=\mathfrak{m}\mathscr P U$ and $H=-a\mathscr Q U$.
Testing with $V=k^2\mathfrak{m}\psi$ for $\psi\in C_c^\infty$ and using the symmetry of $H$ gives
\begin{equation}\label{eq:linear-collar}
 \mathscr Lw+\operatorname{div}_\Theta(H\nabla_\Theta v^0)=k^2\mathfrak{m} f .
\end{equation}

For $0<\alpha<1/2$ let $\|\cdot\|_{C^{l,\alpha}_k}$ be the supremum of the $C^{l,\alpha}$ norms on unit balls in the coordinates of~\eqref{eq:frozen}.
Any fixed larger radius gives an equivalent norm since $|k'|/k^2=o(1)$.

\begin{lemma}\label{lem:local-weighted}
For $f\in L^2\cap C^{0,\alpha}_k$ the preceding solution satisfies
\[
 \|U\|_{C^{4,\alpha}_k}+
 \|w/\mathfrak{m}\|_{C^{2,\alpha}_k}+\|H/a\|_{C^{3,\alpha}_k}
 \lesssim\|f\|_{C^{0,\alpha}_k}.
\]
\end{lemma}
\begin{proof}
Fix a center $(t_0,\theta_0,\alpha_0)$ in the original coordinates.
Let $q_0=|\mathrm{e}^{\mathrm{i}\theta}-\mathrm{e}^{\mathrm{i}\theta_0}|^2+|\mathrm{e}^{\mathrm{i}\alpha}-\mathrm{e}^{\mathrm{i}\alpha_0}|^2$ and set
\[
 s_1=\mathcal{F}(t)-\mathcal{F}(t_0),\qquad
 h=\frac{\mathrm{e}^{-\sigma\sqrt{1+s_1^2}}}{1+\sigma^2 k^2 q_0}.
\]
For small fixed $\sigma>0$ and large $J_0$, $h\gtrsim1$ on the rescaled ball $B_8$ and $|\partial^l h|\lesssim\sigma k^lh$ for $l=1,2$, since $|\nabla q_0|\lesssim\sqrt{q_0}$ and $|k'|/k^2+|k''|/k^3=o(1)$.
Since $q_0$ is comparable to the squared angular distance, the integral of $(1+\sigma^2 k^2 q_0)^{-2}$ in the angles is $O((\sigma k)^{-2})$.
Angular integration followed by $\mathrm{d}s_1=k\,\mathrm{d}t$ gives
\[
 \|h\|_2^2\lesssim\sigma^{-2}\int_{\mathbb{R}}\mathrm{e}^{-2\sigma|s_1|}k^{-3}\,\mathrm{d}s_1
 \lesssim_\sigma k_0^{-3},
\]
where the last bound uses $|\mathrm{d}\log k/\mathrm{d}s_1|\leq\sigma/3$.

Multiplication by $h$ and $h^2$ is bounded on $\mathbb{H}$.
By the product rule, both $hZU$ and $h^{-1}Z(h^2U)$ differ from $Z(hU)$ in $L^2$ by at most $C\sigma\|hU\|_{\mathbb{H}}$.
Testing with $h^2U$ and writing the left side as $(hZU,h^{-1}Z(h^2U))_2$ gives
$\|Z(hU)\|_2^2\leq\|hf\|_2\|hU\|_2+C\sigma\|hU\|_{\mathbb{H}}^2$.
For sufficiently small $\sigma$, absorption by~\eqref{eq:collar-space} and rescaling yield
\[
 \|U\|_{H^2(B_8)}\lesssim k_0^{3/2}\|hU\|_{\mathbb{H}}
 \lesssim k_0^{3/2}\|hf\|_2
 \lesssim_\sigma\|f\|_\infty .
\]

In the rescaled coordinates $\mathscr P$ and $\mathscr P^*$ have uniformly elliptic principal matrix $(k_0/k)^2G$, and $\mathscr Q$ is of first order.
For $W=\mathscr P U$, interior estimates applied successively to $\mathscr P^*W=f-\mathscr Q^*\mathscr Q U$ and $\mathscr P U=W$ give $W\in H^2$ and $U\in H^4$ on smaller balls.
By $H^4\hookrightarrow C^{2,\alpha}$ in dimension three and successive Schauder estimates, $W\in C^{2,\alpha}$ and $U\in C^{4,\alpha}$ on $B_1$ with norms bounded by $C\|f\|_{C^{0,\alpha}_k}$.
The result follows from $w/\mathfrak{m}=W$ and $H/a=-\mathscr Q U$.
\end{proof}

To include the bilinear term, let $\eta$ rise smoothly from zero to one on $-2\leq k_a(t-t_a)\leq-1$.
With $w_U,H_U$ the corrections associated with $U$, set
\[
 f_0=-\frac{\mathscr L v^0}{k^2\mathfrak{m}},\qquad
 \mathcal{B}(U,V)=\frac{\eta}{k^2\mathfrak{m}}
     \operatorname{div}_\Theta(H_U\nabla_\Theta w_V).
\]
Both sources vanish for $t\leq t_a-2/k_a$.
The corresponding closed subspace of $C^{0,\alpha}_k$ lies in $L^2$ since the remaining cylinder has finite volume.
By~\eqref{eq:weight-decay}, $\|f_0\|_{C^{0,\alpha}_k}=o(1)$.
In the bilinear term the two angular derivatives contribute $k^2$ and the corrections contribute $a\mathfrak{m}$.
The scaled product rule gives
\begin{equation}\label{eq:bilinear}
 \|\mathcal{B}(U,V)\|_{C^{0,\alpha}_k}
 \lesssim\|a\|_\infty\|U\|_{C^{4,\alpha}_k}\|V\|_{C^{4,\alpha}_k}.
\end{equation}
Since $\|a\|_\infty=o(1)$, Lemma~\ref{lem:local-weighted} and~\eqref{eq:bilinear} make
$f\mapsto f_0-\mathcal{B}(\mathscr N^{-1}f,\mathscr N^{-1}f)$ a contraction of the closed unit ball of this subspace into itself.
Write $U=\mathscr N^{-1}f$ at the fixed point.
Then~\eqref{eq:linear-collar} and $\eta=1$ for $t\geq t_a$ give
\begin{equation}\label{eq:exact-collar}
 \mathscr L(v^0+w)+\operatorname{div}_\Theta(H\nabla_\Theta(v^0+w))=0 .
\end{equation}

On every rescaled ball, including those meeting the cutoff region, the fixed point satisfies
\[
 k_0^{-2}\mathscr L\frac{w}{\mathfrak{m}_0}
 +\eta\operatorname{div}_y\left(H\nabla_y\frac{w}{\mathfrak{m}_0}\right)
 =-\frac{\mathscr L v^0}{k_0^2\mathfrak{m}_0}
  -\operatorname{div}_y\left(\frac{H}{a_0}\nabla_y\frac{v^0}{D_0}\right).
\]
The operator on the left is uniformly elliptic since $H/a$ is bounded and $\|a\|_\infty=o(1)$.
By~\eqref{eq:weight-decay} and~\eqref{eq:frozen}, the first source and $v^0/D_0$ have uniform bounds in every $C^l$ norm.
Starting with $H/a_0\in C^{3,\alpha}$, Schauder estimates give $w/\mathfrak m_0\in C^{4,\alpha}$, then $U\in C^{6,\alpha}$ by $\mathscr P U=w/\mathfrak{m}$, and hence $H/a_0\in C^{5,\alpha}$.
Iteration on nested balls gives, without increasing $J_0$,
\begin{equation}\label{eq:weighted-bounds}
 k^{-l}|\partial^l w|\lesssim_l aD,\qquad
 k^{-l}|\partial^l H|\lesssim_l a .
\end{equation}

\subsection{Matching the entrance}

The corrections $w,H$ need not vanish at $t_a$.
By~\eqref{eq:exact-collar} the angular mean of $v^0+w$ is affine for $t\geq t_a$.
It vanishes identically since both it and its derivative tend to zero at $T$ by~\eqref{eq:raw}, \eqref{eq:weighted-bounds} and the decay of $\mathfrak{B}$.
For $s=k_a(t-t_a)$ let $\rho$ rise smoothly from zero to one on $[1,2]$ and put $\widetilde v=v^0+\rho w$, $\widetilde H=\rho H$.
Since $k_a(T-t_a)\to\infty$, this band lies before the first peak and the support of $\chi$ for large $J_0$.
Thus $S=I$, $a=k_a^{-5}$ and $D=\sqrt2\mathrm{e}^{-s}$ there.
The entrance field $v^0$ has zero angular mean on the band, as do $w$ and $\widetilde v$.
On the dilated torus $(x,y)=k_a(X,Z)$ set $V=\mathrm{e}^s\widetilde v$ and seek a symmetric angular matrix $B$ satisfying
\[
 \operatorname{div}_{x,y}(B\nabla_{x,y}V)=g,\qquad
 g=-\mathrm{e}^{s} k_a^{-2}\big(\mathscr L\widetilde v+
               \operatorname{div}_\Theta(\widetilde H\nabla_\Theta\widetilde v)\big).
\]
The source $g$ has zero angular mean and vanishes to all orders at both ends of the band.
By~\eqref{eq:weighted-bounds}, $g$ and $V-\cos x-\cos y$ are $O_l(k_a^{-5})$ in $C^l(s,x,y)$.

In disjoint boxes of fixed small size about $\pi\mathbb{Z}^2$ modulo the periods, $|V_{xx}|\geq1/2$ and $V_x$ changes sign across the vertical faces.
Thus $V_x=0$ defines a smooth graph $x=X_*(s,y)$ with uniformly bounded derivatives of positive order.
Start with the single entry
\[
 B_{11}=\chi_0\frac{\int_{X_*}^x g(s,r,y)\,\mathrm{d}r}{V_x},
\]
where $\chi_0$ is supported inside each box and equals one near its center.
As in the proof of Lemma~\ref{lem:core-band}, division by $x-X_*$ in both numerator and denominator gives a smooth quotient of size $O_l(k_a^{-5})$.
Where $\chi_0=1$, we have $\partial_x(B_{11}V_x)=g$.
The remaining source $g_0=g-\partial_x(B_{11}V_x)$ has mean zero and vanishes on fixed disks about the centers.
On the dilated torus put $F=\nabla\Delta^{-1}g_0$ in $(x,y)$.
The $L^1$ bound for the gradient of the Green function scales by $k_a$, giving
$\|F\|_{C^l}\lesssim k_a\|g_0\|_{C^l}\lesssim_l k_a^{-4}$.
On each disk $\operatorname{div}F=0$, so $F=\nabla^\perp h$ with $h$ zero at the center and the same bounds, including $s$ derivatives, by line integration.
Subtract $\nabla^\perp(\chi_1h)$ with $\chi_1$ supported in the disk and equal to one on a smaller disk.
This preserves the divergence and the estimates and makes $F$ vanish near the centers.
Now $\xi=\nabla_{x,y}V$ satisfies $|\xi|\gtrsim1$ on $\operatorname{supp}F$.
Add to $B$ the symmetric matrix
\[
 \frac{F\otimes\xi+\xi\otimes F-(F\cdot\xi)I}{|\xi|^2},
\]
which sends $\xi$ to $F$ and extends by zero near the centers.
For fixed $V$ the construction is linear in $g$ and depends smoothly on $s$, so $B$ extends smoothly by zero off the band.

Thus $v=\widetilde v$ solves the equation for $\widehat A=\operatorname{diag}(1,S+\widetilde H+B)$, with~\eqref{eq:tail-entrance} for $0<s<1$.
Uniform positivity follows from~\eqref{eq:weighted-bounds} and $B=O(k_a^{-4})$.
On late intervals $S=S_{\mathrm g}$, so~\eqref{eq:raw},~\eqref{eq:lower} and~\eqref{eq:weighted-bounds} give~\eqref{eq:tail-shape}.
Since $k\mathfrak{B}\to0$, $v$ and $\nabla v$ vanish uniformly at $T$ and $v$ is Lipschitz.

\subsection{Choice of coefficients and the integral estimate}

\begin{proof}[Completion of the proof of Proposition~\ref{prop:collar}]

Write $P_v=\nabla_\Theta v/(k\mathfrak{B})$, so $\omega\asymp|P_v|$.
To prove~\eqref{eq:tail-budget}, we vary two real parameters near large peaks and the two angles where the entrance dominates.

\medskip
\noindent\textit{Step 1. Dependence on the coefficients.}
Let $\beta$ collect the real and imaginary parts of the random coefficients.
For two choices $\beta,\beta'$ write $\Delta$ for the difference in that order and set $h=|\beta-\beta'|$.
The weights $D,\mathfrak{m},a$ and the operator $\mathscr P$ are independent of $\beta$.
For fixed arguments $\mathcal{B}$ depends on $\beta$ only through $H_U=-a\mathscr Q U$.
Thus the coefficients of $\mathscr Q,\mathcal{B}$ are affine in $\beta$ and those of $\mathscr N$ are at most quadratic.
By~\eqref{eq:raw} and~\eqref{eq:lower} their differences are $O_l(h)$ in rescaled $C^l$ norms.
Together with~\eqref{eq:weight-decay} and the bounds on $U'=U_{\beta'}$, this gives
\[
 \|\Delta f_0\|_{C^{0,\alpha}_k}
 +\|(\Delta\mathscr N)U'\|_{C^{0,\alpha}_k}
 +\|(\Delta\mathcal{B})(U',U')\|_{C^{0,\alpha}_k}
 \lesssim h .
\]
Subtracting the weak equations on compactly supported smooth tests gives
\[
 \begin{aligned}
 \mathscr N_\beta\Delta U
 &=\Delta f_0-(\Delta\mathscr N)U'-(\Delta\mathcal{B})(U',U')\\
 &\quad-\mathcal{B}_\beta(\Delta U,U_\beta)-\mathcal{B}_\beta(U',\Delta U).
 \end{aligned}
\]
The first three terms vanish for $t<t_a$ since the entrance waves are fixed.
The last two vanish for $t\leq t_a-2/k_a$ by the cutoff $\eta$.
Thus the right side belongs to $L^2$, and the weak identity extends by density to all tests in the common space $\mathbb{H}$.
Lemma~\ref{lem:local-weighted} and~\eqref{eq:bilinear} give
$\|\Delta U\|_{C^{4,\alpha}_k}\lesssim h+\|a\|_\infty\|\Delta U\|_{C^{4,\alpha}_k}$.
Absorbing the last term and using $w=aD\mathscr P U$ gives
\begin{equation}\label{eq:collar-difference}
 \frac{|\nabla_\Theta\Delta w|}{k\mathfrak{B}}\lesssim ah\lesssim k^{-w_*}h .
\end{equation}
In particular $P_v$ is jointly continuous in the point and the finite parameter vector since $v=v^0+\rho w$.

\medskip
\noindent\textit{Step 2. Small gradients at a peak.}
Fix a small $c_0>0$ and a point where some active peak satisfies $\mathrm{e}^{g_{ji}}\geq c_0\mathfrak{B}$.
Here $\rho=1$ since the first peak starts beyond the entrance correction band.
By Lemma~\ref{lem:lower} and~\eqref{eq:slow}, two distinct directions $e^{(1)},e^{(2)}\in\mathcal{E}$ off the entrance axes satisfy
\[
 q_r=\mathrm{i}\frac{C_{e^{(r)}}}{\mathfrak{B}},\qquad
 |q_r|\gtrsim c_0,\qquad
 \frac{\nabla_\Theta C_{e^{(r)}}}{k\mathfrak{B}}
 =q_r e^{(r)}+O(k^{-b}),\qquad r=1,2 .
\]
For each $r$ select $t_r\in\{\Re q_r,-\Im q_r\}$ of maximal modulus and vary the corresponding real or imaginary part of $\beta_{e^{(r)}}$.
The choice depends on the point alone.
Fix the other parameters and denote the two selected ones by $\xi\in[1,2]^2$.
Put $d_*=\min_{e,e'\in\mathcal{E},\,e\ne e'}|\det(e,e')|>0$.
Since $\sigma_{\min}((e^{(1)},e^{(2)}))\geq d_*/\sqrt2$ and $|t_r|\geq |q_r|/\sqrt2$, the linear part $M_0$ of $\xi\mapsto\nabla_\Theta v^0/(k\mathfrak{B})$ satisfies
\[
 M_0=(t_1e^{(1)},t_2e^{(2)})+O(k^{-b}),\qquad
 \sigma_{\min}(M_0)\geq c c_0d_*-Ck^{-b}.
\]
Writing $P_v(\xi)$ for the normalized gradient at this point, \eqref{eq:collar-difference} gives
\[
 |P_v(\xi)-P_v(\xi')|
 \geq (c c_0d_*-Ck^{-b}-Ck^{-w_*})|\xi-\xi'|
 \geq c_*|\xi-\xi'|
\]
with $c_*>0$ for sufficiently large $J_0$.
Thus $\{\xi:|P_v(\xi)|<s\}$ has diameter $O(s)$ and area $O(s^2)$.
Integrating first in these two independent uniform parameters gives, at every such point,
\begin{equation}\label{eq:collar-small}
 \mathbb{P}(|P_v|<s)\lesssim s^2,\qquad 0<s<1 .
\end{equation}

\medskip
\noindent\textit{Step 3. Small gradients near the entrance.}
Let $\mathcal{A}_t$ consist of the angles where every active peak satisfies $\mathrm{e}^{g_{ji}}<c_0\mathfrak{B}$.
Here $\chi_{\mathrm{in}}=1$, $k=k_a$ and $\mathfrak{B}=\mathrm{e}^{-\mathcal F}$.
Gaussian summation bounds the other waves by $O(c_0\mathfrak{B})$ through two scaled derivatives.
For $\mathcal{A}_t\neq\varnothing$, set $y=k\Theta$ and $R(y)=\mathrm{e}^{\mathcal F}\nabla_\Theta v/k$ on the full rescaled torus.
On $\mathcal{A}_t$ we have $R=P_v$ and, by~\eqref{eq:weighted-bounds} and the entrance correction,
\[
 |R+(\sin y_1,\sin y_2)^\top|
 +|\nabla_y R+\operatorname{diag}(\cos y_1,\cos y_2)|
 \lesssim c_0+o(1).
\]

Cover the rescaled torus by $O(k^2)$ squares of fixed small side length with bounded overlap.
At an entrance point $y_*$ with $|R(y_*)|<s$, both sines are small, so $\sigma_{\min}(\nabla_y R(y_*))\geq1/2$ for small $s,c_0$ and large $J_0$.
By~\eqref{eq:loglip}, $\mathfrak{B}\asymp\mathfrak{B}(y_*)$ throughout its square, even outside the entrance set.
Hence~\eqref{eq:raw} and~\eqref{eq:weighted-bounds} give $|\nabla_y^2R|\lesssim1$ there.
Choose the side length so that $\nabla_y R$ varies by at most $1/4$.
Integration along segments gives $|R(y)-R(y')|\geq|y-y'|/4$ on the square.
Writing $Q$ for its preimage in the original angles, we obtain
$|Q\cap\mathcal{A}_t\cap\{|P_v|<s\}|\lesssim k^{-2}s^2$.
This holds for all $0<s<1$ by increasing the constant.

\medskip
\noindent\textit{Step 4. Integration.}
Put $W=K^p a^\zeta$.
Since $k^{-1}|\nabla_\Theta\log a|=o(1)$, we have $\sup_Q W\lesssim\inf_Q W$.
The layer cake formula and $\int_0^1s^{1-p}\,\mathrm{d}s<\infty$ give
\[
 \int_{Q\cap\mathcal{A}_t}W\omega^{-p}\,\mathrm{d}\vartheta
 \lesssim k^{-2}\sup_Q W
 \lesssim\int_Q W\,\mathrm{d}\vartheta .
\]
On the complement of $\mathcal{A}_t$, \eqref{eq:collar-small} gives $\mathbb E\,\omega^{-p}\lesssim1$ pointwise by the same formula.
Since $W$ and $\mathcal{A}_t$ are deterministic, bounded overlap and Tonelli's theorem bound the expectation in~\eqref{eq:tail-budget} by a constant times the integral of $W$.
Off $E^+$ use $a=k^{-5}$ and $|I_j|\lesssim K_j^{-b}$.
On $E^+$ use $a\leq k^{-w_*}$ and~\eqref{eq:area}.
Since $5\zeta=p$,~\eqref{eq:packet-balance} gives
\[
 \sum_{j\geq J_0-3}\int_{I_j} K^p a^{p\lambda}\,\mathrm{d}\vartheta\,\mathrm{d}t
 \lesssim\sum_{j\geq J_0-3}
 \big(K_j^{p-b-5\zeta}+K_j^{p-2+b+4\alpha_*-\zeta w_*}\big)
 =\sum_{j\geq J_0-3}\big(K_j^{-b}+K_j^{-\varepsilon}\big)<\infty .
\]
The integral in~\eqref{eq:tail-budget} is therefore finite almost surely.
Fix one such choice of the coefficients.
\end{proof}
\section*{Acknowledgments}
L.~Chen was supported in part by the National Natural Science Foundation of China (Grant No.~12622108) and Beijing Institute of Technology (Grant No.~2022CX01002).
Y.~Jiang was supported in part by the National Key R\&D Program of China (Grant No.~2024YFA1012302) and the Hong Kong Research Grants Council (Project No.~JRFS2627-1S06).
H.~Liu was supported by the General Research Fund of the Hong Kong Research Grants Council (Project Nos.~11311122, 11304224, and 11303125).

\section*{Generative AI disclosure}
The idea for the present counterexamples grew out of our two companion works on Calder\'on's problem at low regularity~\cite{chen2026determining,chen2026revisiting}.
We first worked through the construction of the three-dimensional counterexample by OpenAI~\cite{openai2026nonuniqueness}.
Building on our understanding of this construction, we used GPT to develop the $W^{1,p}$ counterexamples presented in this paper.
The authors independently checked and finalized all mathematical statements, proofs, and references and take full responsibility for the content of the paper.

\bibliographystyle{plain}
\bibliography{nonuniqueness}

\begin{thebibliography}{10}

\bibitem{astala2016borderlines}
Kari Astala, Matti Lassas, and Lassi P{\"a}iv{\"a}rinta.
\newblock The borderlines of invisibility and visibility in {Calder{\'o}n}'s
  inverse problem.
\newblock {\em Analysis \& PDE}, 9(1):43--98, 2016.

\bibitem{astala2006calderon}
Kari Astala and Lassi P{\"a}iv{\"a}rinta.
\newblock {Calder{\'o}n}'s inverse conductivity problem in the plane.
\newblock {\em Annals of Mathematics}, 163(1):265--299, 2006.

\bibitem{brown2022inverse}
Russell~M. Brown and Landon~D. Gauthier.
\newblock Inverse boundary value problems for polyharmonic operators with
  non-smooth coefficients.
\newblock {\em Inverse Problems and Imaging}, 16(4):943--966, 2022.

\bibitem{brown2003uniqueness}
Russell~M. Brown and Rodolfo~H. Torres.
\newblock Uniqueness in the inverse conductivity problem for conductivities
  with {$3/2$} derivatives in {$L^p$}, {$p>2n$}.
\newblock {\em Journal of Fourier Analysis and Applications}, 9(6):563--574,
  2003.

\bibitem{calderon2006inverse}
Alberto~P. Calder{\'o}n.
\newblock On an inverse boundary value problem.
\newblock {\em Computational \& Applied Mathematics}, 25(2--3):133--138, 2006.
\newblock Originally published in 1980.

\bibitem{caro2016global}
Pedro Caro and Keith~M. Rogers.
\newblock Global uniqueness for the {Calder{\'o}n} problem with {Lipschitz}
  conductivities.
\newblock {\em Forum of Mathematics, Pi}, 4:e2, 2016.
\newblock 28 pages.

\bibitem{chen2026determining}
Lu~Chen, Yan Jiang, Hongyu Liu, and Longyue Tao.
\newblock Determining {$W^{1,2}$} conductivities for {Calder{\'o}n}'s problem
  in {$\mathbb{R}^n$}.
\newblock \href{https://arxiv.org/abs/2610.01529}{arXiv:2610.01529} (revised
  version), 2026.

\bibitem{chen2026revisiting}
Lu~Chen, Yan Jiang, Hongyu Liu, and Longyue Tao.
\newblock Revisiting the borderline between visibility and invisibility in the
  {Calder{\'o}n} problem.
\newblock \href{https://arxiv.org/abs/2612.17170}{arXiv:2612.17170} (see also
  \href{https://arxiv.org/abs/2612.17170v3}{v3}), 2026.

\bibitem{costabel2010bogovskii}
Martin Costabel and Alan McIntosh.
\newblock On {Bogovski\u{\i}} and regularized {Poincar\'e} integral
  operators for {de Rham} complexes on {Lipschitz} domains.
\newblock {\em Mathematische Zeitschrift}, 265(2):297--320, 2010.

\bibitem{garofalo1987unique}
Nicola Garofalo and Fang-Hua Lin.
\newblock Unique continuation for elliptic operators: A geometric-variational
  approach.
\newblock {\em Communications on Pure and Applied Mathematics}, 40(3):347--366,
  1987.

\bibitem{gilbarg2001elliptic}
David Gilbarg and Neil~S. Trudinger.
\newblock {\em Elliptic Partial Differential Equations of Second Order}.
\newblock Classics in Mathematics. Springer, Berlin, Heidelberg, second
  edition, 2001.

\bibitem{greenleaf2003anisotropic}
Allan Greenleaf, Matti Lassas, and Gunther Uhlmann.
\newblock Anisotropic conductivities that cannot be detected by {EIT}.
\newblock {\em Physiological Measurement}, 24(2):413--419, 2003.

\bibitem{greenleaf2003nonuniqueness}
Allan Greenleaf, Matti Lassas, and Gunther Uhlmann.
\newblock On nonuniqueness for {Calder{\'o}n}'s inverse problem.
\newblock {\em Mathematical Research Letters}, 10(5--6):685--693, 2003.

\bibitem{haberman2015uniqueness}
Boaz Haberman.
\newblock Uniqueness in {Calder{\'o}n}'s problem for conductivities with
  unbounded gradient.
\newblock {\em Communications in Mathematical Physics}, 340(2):639--659, 2015.

\bibitem{haberman2013uniqueness}
Boaz Haberman and Daniel Tataru.
\newblock Uniqueness in {Calder{\'o}n}'s problem with {Lipschitz}
  conductivities.
\newblock {\em Duke Mathematical Journal}, 162(3):497--516, 2013.

\bibitem{kohn2008cloaking}
Robert~V. Kohn, Haiping Shen, Michael~S. Vogelius, and Michael~I. Weinstein.
\newblock Cloaking via change of variables in electric impedance tomography.
\newblock {\em Inverse Problems}, 24(1):015016, 2008.
\newblock 21 pages.

\bibitem{openai2026nonuniqueness}
{OpenAI}.
\newblock Nonuniqueness for bounded measurable scalar conductivities in three
  dimensions.
\newblock
  \href{https://github.com/openai/math/blob/main/preprints/Nonuniqueness-for-Bounded-Measurable-Scalar-Conductivities-in-Three-Dimensions-September-23-2026/paper.pdf}{OpenAI
  Math Release preprint}, September 2026.

\bibitem{uhlmann2009electrical}
Gunther Uhlmann.
\newblock Electrical impedance tomography and {Calder{\'o}n}'s problem.
\newblock {\em Inverse Problems}, 25(12):123011, 2009.
\newblock 39 pages.

\bibitem{weber2018sobolev}
Joa Weber.
\newblock Introduction to {Sobolev} spaces.
\newblock
  \href{https://www.math.stonybrook.edu/~joa/PUBLICATIONS/SOBOLEV.pdf}{Lecture
  notes, UNICAMP}, 2018.
\newblock Revised November 17, 2025.

\end{thebibliography}
\end{document}